\documentclass[11pt]{amsart}
\usepackage{verbatim}
\usepackage{latexsym}
\usepackage{amsmath,amsthm,amssymb, amscd,color,url,mathtools}
\usepackage{mathrsfs}
\usepackage[all]{xy}
\usepackage[all]{xy}
\usepackage{tikz}
\usepackage{tikz-cd}
\usepackage{mathabx}
\usetikzlibrary{decorations.pathmorphing}
\usepackage{anysize}
\usepackage{enumerate}
\marginsize{2.5cm}{2.5cm}{2.5cm}{2.5cm}

\usepackage[colorlinks=true,
            citecolor={red!60!black},
            linkcolor=blue,
            urlcolor=blue]{hyperref}

\input xy \xyoption{all}
\usepackage{blkarray}  
\usepackage{framed}
\usepackage[utf8]{inputenc}

\usepackage{soul}

\theoremstyle{definition}
\newtheorem{theorem}{Theorem}[section]
\newtheorem{proposition}[theorem]{Proposition}
\newtheorem{lemma}[theorem]{Lemma}
\newtheorem{corollary}[theorem]{Corollary}
\newtheorem{definition}[theorem]{Definition}

\newtheorem{remark}[theorem]{Remark}

\newtheorem{example}[theorem]{Example}

\newtheorem{subsec}[theorem]{}

\newtheorem*{thm}{Theorem}
\newtheorem*{thma}{Theorem A}
\newtheorem*{thmb}{Theorem B}
\newtheorem*{thmc}{Theorem C}

\newtheorem*{defn}{Definition}

\newenvironment{myeq}[1][]
{\stepcounter{theorem}\begin{equation}\tag{\thetheorem}{#1}}
{\end{equation}}

\newenvironment{mysubsection}[2][]
{\begin{subsec}\begin{upshape}\begin{bfseries}{#2.}
			\end{bfseries}{#1}}
		{\end{upshape}\end{subsec}}

\newcommand{\RR}{\mathbb{R}}

\newcommand{\Nrv}{{\textbf{Nrv}_G}}
\newcommand{\nrv}{{\textbf{Nrv}}}

\newcommand{\dGGH}{\emph{d}_{\text{GH}}^G}
\newcommand{\dGH}{d_{\mathrm{GH}}}
\newcommand{\M}{\mathcal{M}}
\newcommand{\Mg}{\mathcal{M}_G}

\newcommand{\Sg}{{S}_G}

\newcommand{\dm}[1]{\operatorname{diam}(#1)}
\newcommand{\vr}[1]{\operatorname{Rips}}

\newcommand{\K}{\mathcal{K}}
\newcommand{\F}{\mathcal{F}}
\newcommand{\f}{\hat{f}}
\newcommand{\sig}{\hat{\sigma}}
\newcommand{\St}[1]{\operatorname{St}(#1)}
\newcommand{\Lk}[1]{\operatorname{Lk}(#1)}
\newcommand{\Ck}{\mbox{CAT}(\kappa)}
\newcommand{\ck}{\mbox{CBA}(\kappa)}

\makeatletter \def\blfootnote{\xdef\@thefnmark{}\@footnotetext}\makeatother

\numberwithin{equation}{section}

\numberwithin{equation}{section}

\begin{document}

\title[Equivariant Latschev's theorem]{Equivariant Latschev's theorem}

\author[K. Halder]{Kushal Halder}
\address{Department of Mathematics and Statistics, Indian Institute of Technology Kanpur, India}
\email{halderkushalr24@gmail.com/kushalh24@iitk.ac.in}

\author[S. Sau]{Subhankar Sau}
\address{Department of Mathematics and Statistics, Indian Institute of Technology Kanpur, India}
\email{subhankarsau18@gmail.com}

\author[D.Sen]{Debasis Sen}
\address{Department of Mathematics and Statistics, Indian Institute of Technology Kanpur, India}
\email{debasis@iitk.ac.in}



\date{\today}
\dedicatory{}

\abstract
We study the reconstruction of equivariant homotopy types of compact length spaces with curvature bounded above in the sense of Alexandrov, using Vietoris-Rips complexes. Let a finite group $G$ act isometrically on such a space. We prove an equivariant version of Hausmann's theorem, showing that the Vietoris-Rips complex of the space is $G$-homotopy equivalent to the space itself at sufficiently small scales. We then address an equivariant version of Latschev's reconstruction problem, where the underlying space is replaced by a sufficiently close compact metric sample equipped with an isometric $G$-action. To prove this we introduce a new construction named the orbit Rips complex. Using this construction with the equivariant Hausmann theorem, we prove a quantitative equivariant version of Latschev's theorem. We provide explicit bounds on both the reconstruction scale and the allowed $G$-Gromov-Hausdorff distance. As a consequence, we obtain an equivariant topological stability theorem: sufficiently close compact length spaces with curvature bounded above, equipped with isometric $G$ action, have the same $G$-homotopy type. These results extend classical reconstruction and stability theorems to the equivariant setting and provide quantitative control over the recovery of equivariant homotopy types from metric samples.

\endabstract

\maketitle

\section{Introduction}
A central goal of Topological Data Analysis (TDA) is to recover topological information about an unknown space from finite, possibly noisy metric samples. More precisely, suppose an unknown geometric space $\M$ is observed through a finite sample $S$ that is close to $\M$ in the \emph{Gromov-Hausdorff distance} $\dGH$. 
The fundamental question is whether we can construct a topological space $\M'$ from $S$ whose topology faithfully reflects that of $\M$. Although various approaches to this reconstruction problem have been studied extensively over the past two decades, our work focuses primarily on recovering the homotopy type of $\M$, that is, constructing a space $\M'$ homotopy equivalent to $\M$.

In recent years, the problem of shape reconstruction has attracted significant interest in both theoretical geometry and applied data science. When the underlying space $\M$ is a differentiable manifold, its reconstruction from finite samples has been studied extensively, leading to well-developed methods closely related to manifold learning. These methods have also found applications in machine learning and artificial Intelligence. In particular, several works, including \cite{TdL00,FIKLN20, FIKLN25, FILN25, GPVW12, BG14, FMN16}, study the problem of reconstructing $C^2$-manifolds from finite samples. The underlying differentiable structure plays an important role in these reconstruction results. Another important geometric property proved by Federer\cite{Fed59} is that closed submanifolds of $\mathbb{R}^n$ have positive reach. This plays a central role in many manifold reconstruction schemes; see, for example, \cite{FIKLN20, FILN25, GPVW12}.

However, many spaces that arise in metric geometry do not possess a smooth manifold structure. Such spaces may exhibit geometric features such as sharp corners, branching points, cusps, or strata of different dimensions. Examples include simplicial complexes, pinched spaces, and stratified spaces, as well as more general compact subsets of Euclidean spaces. Since the techniques developed for smooth manifold reconstruction rely heavily on differentiability, they are not directly applicable to these broader classes of spaces. This motivates the study of reconstruction problems for broader classes of metric spaces. 

In this work, we consider metric spaces with curvature bounded above in the sense of Alexandrov(see Definition \ref{CBA_def}). We also take into account isometric actions of finite groups on these spaces. Without relying on the differentiable structure of the underlying space, the aim is to reconstruct the underlying space up to homotopy equivalence, as the geometric realization of an abstract simplicial complex. In the equivariant setting, this requires constructing a simplicial complex equipped with a compatible $G$-action whose geometric realization is $G$-homotopy equivalent to the original space. A natural choice of such a simplicial model is the \emph{Vietoris–Rips complex}. The construction was introduced by Vietoris\cite{Vietoris27}, later used by Rips in the study of hyperbolic groups, and popularized by Gromov\cite{Gromov87} who called it \emph{Rips complex}. The name ``Vietoris–Rips complex" is due to Hausmann\cite{HM95}.

\begin{defn}[Vietoris-Rips complex]
  Let $(\M,d_\M)$ be a metric space and let $r>0$. The Vietoris–Rips complex of $\M$ at scale $r$, denoted by $\vr~(M,r)$, is the abstract simplicial complex whose vertices are the points of $\M$ and whose simplices are the finite subsets of $\M$ with diameter strictly less than $r$. In other words, a finite subset ${x_0,x_1,\dots,x_k}$ spans a $k$-simplex in $\vr~(M,r)$ if and only if
$\dm{\{x_0,x_1,\ldots,x_k\}}<r$.  
\end{defn} 
\noindent When $\M$ is equipped with an isometric action of $G$, this action naturally induces a simplicial $G$-action on the Rips complex $\vr~(M,r)$. Although several other simplicial constructions, such as Alpha complexes, Delaunay complexes, and Witness complexes, are available in the TDA literature, we restrict our attention to Vietoris–Rips complexes throughout this work.

Understanding the homotopy type of Vietoris-Rips complexes is a challenging problem, even for simple metric spaces, as their topology can vary significantly with the choice of the scale parameter $r$. A classical example illustrating this phenomenon is given by Hausmann \cite{HM95}, who considers the $n$-th roots of unity on the circle $\mathbb{S}^1$ equipped with the geodesic distance. As the scale parameter increases, the resulting Vietoris–Rips complex exhibits several distinct topological types:
    \begin{itemize}
        \item For $r \le 2\pi/n$ the complex consists of $n$ isolated points.
        \item For $2\pi/n < r \le 4\pi/n$ and $n \ge 4$, it is an $n$-sided polygon, hence has the the homotopy type of $\mathbb{S}^1$.
        \item For $4\pi/n < r < 6 \pi /n$ and $n \geq 6$, its geometric realization is a combinatorial surface. More precisely, it is:
            \begin{itemize}
                \item a sphere $\mathbb{S}^2$(an octahedron) if $n=6$,
                \item a band $\mathbb{S}^1 \times[0,1]$ for $n\geq 8$ is even,
                \item a Möbius band for $n \ge 7$ odd.
            \end{itemize} 
         Moreover, the spherical case admits a higher-dimensional generalization: if $n = 2m$ and $(m-1)\pi/m < r < \pi$, the Vietoris-Rips complex is a triangulation of $\mathbb{S}^{m-1}$.
    \end{itemize}
This example illustrates how drastically the topology of a Vietoris-Rips complex can change with the scale parameter, emphasizing the importance of identifying appropriate bounds on the reconstruction scale. 

 Two classical results provide a foundation for understanding the homotopy type of Vietoris–Rips complexes when the underlying space is a closed Riemannian manifold $\M$. The first is Hausmann's theorem \cite{HM95}, which shows that, at sufficiently small scales, the geometric realization of Vietoris–Rips complex of the entire manifold has the same homotopy type as the manifold itself. More precisely, 
 \begin{thm}[Hausmann's Theorem \cite{HM95}]
     Let $\M$ be a closed Riemannian manifold and $\rho(\M)$ its convexity radius (see \eqref{Eq_convexity radius} for definition). Then for any $0 < r < \rho(\M)$  we have a homotopy equivalance
    $$|\vr~(\M,r)| \simeq \M.$$ 
 \end{thm}

\noindent As a consequence of this result, Hausmann asked a natural question: whether the same homotopy type can be recovered when the entire manifold is replaced by a finite or, more generally, an arbitrary metric sample.  Latschev \cite{LJ01} answered this question affirmatively. He proved the following, 
\begin{thm}[Latschev's Theorem \cite{LJ01}]
Let $\M$ be a closed Riemannian manifold, there exists a constant $\epsilon_0>0$ such that, for every $0< r \leq\epsilon_0$, one can find $\delta>0$ satisfying 
    $$|\vr~(S,r)| \simeq \M$$
whenever $S$ is a metric space with $\dGH(\M,S) <\delta$.
\end{thm}
\noindent Although this theorem is a major stepping stone for reconstructing manifolds from noisy data, it is purely qualitative: it tells us that valid choices of $\epsilon_0$ and $\delta$ exist, without saying how to actually pick them for a given manifold $\M$. 

Majhi \cite{Majhi25} address this gap by proving a quantitative version of Latschev’s theorem, giving explicit bounds on the scale $r$ and the allowed noise $\dGH(\M,S)$ using two natural geometric quantities of $\M$-its convexity radius and an upper bound on its sectional curvature. His approach also carries over cleanly to reconstructing Euclidean submanifolds in terms of their reach (see \cite{Majhi25}). Recently, Komendarczyk-Majhi-Tran\cite{KMT26} extended this reconstruction technique to compact spaces of \emph{curvature bounded above} in the sense of Alexandrov (see \ref{CBA_def}). The theorem is stated as follows,

\begin{thm}[Quantative Version of Latschev's Theorem \cite{KMT26}]
Let $\M$ be a compact geodesic space with curvature $\leq \kappa$. Let $S$ be a compact metric space and $\beta>0$ a number such that 
    $$\frac{1}{\zeta}\dGH(\M,S)< \beta < \frac{1}{1+2\zeta}\Delta(\M)$$
for some $0 < \zeta < 1/14$. Then $|\vr~(S,\beta)| \simeq \M$.    
\end{thm}
 
\noindent As a consequence, they established a stability theorem showing that sufficiently close(in the Gromov-Hausdorff distance) compact spaces of curvature bounded above are homotopy equivalent. More precisely, they proved the following.

\begin{thm}[Stability Theorem \cite{KMT26}]
  Let $\M,\M '$ be compact spaces with curvature $ \leq \kappa$. For any $\zeta \in (0,\frac{1}{14}]$. let $r$ be a number satisfying $0 < r < \frac{1}{1+2\zeta} \min \{\Delta(\M), \Delta(\M')\}$. If $\M$ and $\M'$ satiesfy $\dGH(\M, \M') < \zeta r$, then 
    $$\M \simeq \M'.$$
\end{thm}

The reconstruction problem becomes considerably richer in the presence of symmetries. Indeed, when a finite group acts isometrically on a metric space, its topology is intertwined with the orbit structure and the fixed-point subspaces associated with its subgroups. Then the classical reconstruction by Huasmann and Latschev's theorem recovers only the underlying homotopy type and does not necessarily retain this additional equivariant information. In particular, two spaces may be homotopy equivalent as ordinary topological spaces while having different fixed-point structures and equivariant homotopy types. This leads to two natural questions in the equivariant setting. First, does Hausmann's theorem remain valid when the underlying space carries an isometric action of a group? In other words, is the Rips complex of a compact $G$-metric space (i.e, a metric space equipped with an isometric group action) at sufficiently small scales $G$-homotopy equivalent to the space itself? Second, whether the same $G$-homotopy type can be recovered when the entire manifold is replaced by a finite or, more generally, an arbitrary $G$-invariant metric sample. In this paper, we answer both questions in the more general setting of compact length spaces with curvature bounded above. Throughout the paper we use the notation $\M_G$ to denote a length space with an isometric action of a finite group $G$.

We start by proving the equivariant Hausmann theorem for compact length spaces with curvature bounded above. Using equivariant versions of some of the techniques used in \cite{ZV21}, namely Dowker duality and the equivariant nerve lemma (see \ref{Eq_nerve lemma}), we obtain the following result
     \begin{thma}[Theorem \ref{Equivariant Hausmann Theorem}]
        Let $\Mg$ be a compact length space with curvature bounded above by $\kappa$ and $G$ be a finite group acting on it isometrically. Then, for any $0< r <\Delta(\Mg)$(see \eqref{Eq_condition number}), we have a $G$-homotopy equivalence 
            $$ \vr~(\Mg, r) \simeq_G \Mg.$$ 
    \end{thma}
\noindent We note that a Hausmann-type theorem for Vietoris-Rips metric thickenings was proved by Adamaszek-Adams-Frick in \cite[Theorem 4.2]{AAF18}. Lim-M\'emoli extend the result to the equivariant setting in \cite[Theorem 4]{LM26}.

Our second question is an equivariant version of Latschev's reconstruction problem. While the first theorem recovers the $G$-homotopy type of a space from the Vietoris--Rips complex constructed from the entire space, the next result shows that the same type can be recovered from a sufficiently close $G$-invariant sample. A direct adaptation of the techniques used by \cite{Majhi25} and \cite{KMT26} does not suffice to address this problem, as we explain in Section \ref{Sec_eqiv latschev's thm}. To overcome these difficulties, we introduce a new construction, which we call the \emph{orbit Rips complex}. Combining this construction with the equivariant Hausmann theorem, we obtain an explicit bound on the $G$-Gromov-Hausdorff distance that guarantees the recovery of the full $G$-homotopy type.
    \begin{thmb}[Theorem \ref{Equivariant Latschev's Theorem}]
        Let $\Mg$ be a compact length space with curvature bounded above by $\kappa$ and $G$ be a finite group acting on it isometrically. Let $\Sg$ be a compact metric space equipped with an isometric $G$-action. Suppose $\beta>0$ satisfies
            $$\frac{1}{\zeta} \dGGH(\Mg,\Sg) < \beta < \frac{1}{1+5\zeta}\Delta(\Mg)$$
        for some $0 < \zeta \leq \frac{1}{14}$. Then $|\vr~(\Sg,\beta)| \simeq_G \Mg$.
    \end{thmb}

As a consequence of our reconstruction theorem, we obtain a quantitative equivariant topological stability result. In general, two metric spaces can be arbitrarily close in the Gromov-Hausdorff distance without having the same homotopy type. Our result shows that, within the class of compact length spaces with curvature bounded above, sufficiently small $G$-Gromov-Hausdorff distance ensures that the spaces have the same $G$-homotopy type.
    \begin{thmc}[Theorem \ref{Eq_stability result}]
        Let $\Mg$ and $\Mg'$ be compact length spaces of curvature $\leq \kappa$ and $G$ be a finite group acting isometrically on both spaces. Suppose  
             $$\frac{1}{\zeta} \dGGH(\Mg,\Mg')  < \frac{1}{1+5\zeta} \min \{\Delta(\Mg), \Delta(\Mg')\}$$
        for some $0 < \zeta \leq \frac{1}{14}$. Then $\Mg \simeq _G \Mg'$.
    \end{thmc}

\noindent This result provides an equivariant analogue to the topological stability theorem of Komendarczyk-Majhi-Tran \cite[Theorem C]{KMT26}.

\vspace{0.10cm}

\noindent \textbf{Organization of the paper:} This paper is organized as follows. Section \ref{Sec_prelim} provides the necessary preliminaries. In Section \ref{Sec_equiv Hausmann Thm}, we prove an equivariant version of the Hausmann theorem. Finally, in Section \ref{Sec_eqiv latschev's thm}, we prove an equivariant version of Latschev's theorem and derive the corresponding equivariant stability result.


\section{Preliminaries}\label{Sec_prelim}
In this section, we briefly go through the required backgrounds for our paper, namely the notions of $G$-Gromov--Hausdorff distance, simplicial complex, barycentric subdivision, link of a subcomplex, length space, $\ck$ space, $\Ck$ space, circumcenter, Jung's theorem, and equivariant nerve lemma. 


\begin{mysubsection}{$G$-Gromov--Hausdroff distance} 
For a finite group $G$, a set $M$ is called a $G$-set if it is equipped with a left action of $G$. 
When the set carries some structure, like manifold or smoothness, we require the action to preserve the structure.
A metric space $(M,d)$ is called a $G$-metric space if it is equipped with an isometric action of $G$, that is, 
    $$d(gx,gy)=d(x,y) \quad \forall g \in G \text{ and } x,y \in M.$$

Recall that a \emph{correspondence} $R$ between two sets $M$ and $N$ is any surjective relation $R \subseteq M \times N$, and the set of all correspondences between $M$ and $N$ is denoted by $\mathcal{R}(M, N)$ (see, \cite{BBI01}). By surjective relation, we mean the coordinate projections $\mbox{proj}_M \colon R \to M$ and $\mbox{proj}_N \colon R \to N$ are surjections.

\begin{definition}[G-correspondence](\cite[Definition 8]{LM26})
    Let $M$ and $N$ be two $G$-sets. A correspondence $R$ between $M$ and $N$ is called $G$-\emph{correspondence} if 
        $$(g\cdot m, g\cdot n) \in R$$ 
    for all $(m,n) \in R \subseteq M \times N$ and all $g \in G$. The set of all $G$-correspondences between $M$ and $N$ is denoted by $\mathcal{R}_G(M,N)$.
    \end{definition}
    \begin{definition}[Distortion](\cite[Definition 9]{LM26})
    Let $(M, d_M)$ and $(N, d_N)$ be two bounded metric spaces. For any non-empty relation $R \subseteq M \times N$, its distortion is defined by
        $$\mbox{dis} (R) \coloneq \sup_{(m,n), (m',n') \in R} |d_M(m,m')-d_N(n,n')|.$$  
\end{definition}

\noindent Now, with the help of the definition above, one can define the Gromov-Hausdorff distance as:

\begin{definition}[The $G$-Gromov-Hausdroff distance]\cite[Definition 10]{LM26})\label{GH_distance def.}
    Let $M$ and $N$ be two $G$-metric spaces, the $G$-\emph{Gromov--Hausdorff distance} between $M$ and $N$ is defined as 
        \begin{myeq}\label{Eq_GH distance}
            \dGGH(M,N) \coloneq \frac{1}{2} \inf \{ \mbox{dis}(R) \colon R \in \mathcal{R}_G(M,N)\}.
        \end{myeq}
\end{definition}    

\begin{example}\label{Ex_GGH-vs-GH}
    Let $G=\mathbb{Z}_2=\{e,\sigma\}$ and consider the $G$-metric spaces $M=\{a_0,a_1,c_0,c_1\}$ and $ N=\{b_0,b_1,d_0,d_1\},$ where $\sigma$ interchanges the indices $0\leftrightarrow 1$ within each pair, and the metrics are given by
        $$d_M(a_0,a_1)=2,~ d_M(c_0,c_1)=7, ~ d_M(a_i,c_j)=5, \quad
        d_N(b_0,b_1)=3,~ d_N(d_0,d_1)=3,~  d_N(b_i,d_j)=7.$$
    Both actions are isometric. Consider the correspondence 
        $$R=\{(a_0,b_1),(a_1,b_1),(c_0,d_0),(c_0,d_1),(c_1,b_0)\}\in\mathcal{R}(M,N).$$
    A direct computation gives $\operatorname{dis}(R)=3$ (attained on the pair $(c_0,d_0),(c_0,d_1)$). Thus $d_{GH}(M,N)\leq \tfrac{3}{2}.$    
    Now consider the $G$-correspondence
        $$R_G=\{(a_0,d_1),(a_1,d_0),(c_0,b_1),(c_1,b_0)\}\in\mathcal{R}_G(M,N).$$
    Note that $\operatorname{dis}(R_G)=4$ (attained on $(c_0,b_1),(c_1,b_0)$). Moreover, every $G$-correspondence has distortion at least $4$. 
    Consequently $d^G_{GH}(M,N)=2$, and therefore
        $$d_{GH}(M,N)\leq \frac{3}{2}<2=d^G_{GH}(M,N).$$
\end{example}

\end{mysubsection}


\begin{mysubsection}{Simplicial complex}
An \emph{abstract simplicial complex} is a collection $\K$ of non-empty finite sets called \emph{simplices}, subject to the condition that every subset of a simplex is also a simplex in $\K$. The singleton sets in $\K$ are called \emph{vertices}. 
A simplex $\sigma$ in $\K$ with $(m+1)$-vertices $\{v_0, v_1, \dots, v_m\}$ is called an $m$-simplex which is denoted by $\sigma \coloneq [v_0, v_1, \dots, v_m]$. We denote the vertex set by $V(\K)$ and the set of simplices by $S(\K)$. If $\tau$ is a (proper) subset of $\sigma$ then $\tau$ is called a (\emph{proper}) \emph{face} of $\sigma$.

Let $\K_1$ and $\K_2$ be two abstract simplicial complexes. Let $\phi \colon V(\K_1) \to V(\K_2)$ be a \emph{vertex map}, a map between the vertex sets. We say the vertex map $\phi$ induces a \emph{simplicial map} $\phi \colon \K_1 \to \K_2$ if for all $\sigma \in \K_1$, the image $\phi(\sigma) \coloneq [\phi(v_0), \phi(v_1), \dots, \phi(v_m)]$ is a simplex in $\K_2$.
Two simplicial maps $\phi_1,\phi_2 \colon \K_1 \to \K_2$ are called \emph{contiguous} if for every simplex $\sigma_1 \in \K_1$, there exists a simplex $\sigma_2 \in \K_2$ such that $\phi_1(\sigma_1) \cup \psi_2(\sigma_1)$ is a face of $\sigma_2$.

For an abstract simplicial complex $\K$, the underlying topological space is called its \emph{geometric realization}, denoted by $|\K|$, and defined as the space of all functions $f \colon V \to [0,1]$ satisfying the following:
\begin{enumerate}[(i)]
    \item $\mbox{supp}(f)\coloneq \{v \in V(\K) | f(v) \neq 0\}$ is a simplex of $\K$,
    \item $\displaystyle \sum_{v \in V(\K)} f(v)=1$,
\end{enumerate}
where $\mbox{supp}(f)$ denotes the support of $f$. For $f \in \K$, $v \in V(\K)$, the real number $f(v)$ is called the $v$-\emph{th barycentric coordinate} of $f$. For a simplex $\sigma$, the closed simplex $[\sigma]$ and open simplex $\langle \sigma \rangle$ are defined as 
    $$[\sigma] \coloneq \{f \in |\K| \colon \mbox{supp}(f) \subseteq \sigma\} \quad \text{and} \quad \langle \sigma \rangle \coloneq \{f \in |\K| \colon \mbox{supp}(f)=\sigma\}.$$

In this work, we use the standard metric topology on $|\K|$, see \cite{Span95} for details. A simplicial map $\phi \colon \K_1 \to \K_2$ induces a continuous map $\phi \colon |\K_1| \to |\K_2|$.

A simplicial complex $\K$ is called \emph{pure} if all of its maximal simplices have the exact same dimension. If the maximal complexes are of dimension $m$, then $\K$ is called a pure $m$-simplicial complex.

\end{mysubsection}


\begin{mysubsection}{Barycentric Subdivision}
Let $\K$ be a simplicial complex and $\sigma=[v_0, v_1, \dots, v_m]$ be a simplex in $\K$. The \emph{barycenter} of $\sigma$, denoted by $b_{\sigma}$, is the point of the open simplex $\langle \sigma \rangle$ such that $b_{\sigma}(v_i)=\frac{1}{m+1}$ for all $0 \leq i \leq m$. Using the linearity of simplices, one can also visualize $$b_{\sigma}=\sum_{i=0}^m \frac{1}{m+1}v_i.$$

Let $\K$ be a simplicial complex. A \emph{subdivision} of $\K$ is a simplicial complex $\K'$ such that
\begin{enumerate}[(i)]
    \item the vertices of $\K'$ are the points of $|\K|$,

    \item if $\sigma'$ is a simplex of $\K'$, then there is $\sigma \in \K$ such that $\sigma' \subset [\sigma]$ where $[\sigma]$ is the closed simplex, and

    \item the linear map $h \colon \K' \to \K$ sending each vertex of $\K'$ to the corresponding point of $\K$ is a homeomorphism.
\end{enumerate}
\noindent A \emph{barycentric subdivision} of simplicial complex $\K$, denoted by $\operatorname{sd}(\K)$, is defined as follows. The vertices of $\operatorname{sd}(\K)$ are the barycenters of the simplices of $\K$. The simplices of $\operatorname{sd}(\K)$ are non-empty finite sets $[b_{\sigma_0}, b_{\sigma_1}, \dots, b_{\sigma_m}]$ where $\sigma_{i-1}$ is a proper face of $\sigma_i$ for all $1 \leq i \leq m$ and $\sigma_i \in \K$.

\end{mysubsection}


\begin{mysubsection}{Link of a subcomplex}
    Let $\K$ be a simplicial complex and $\sigma$ be a simplex of $\K$. The \emph{open star} of $\sigma$ in $\K$ is denoted by $\St{\sigma, \K}$, is defined as:
            $$\St{\sigma, \K} \coloneq \bigcup_{\sigma \subseteq \tau} |\tau|^\circ$$
        where $|\tau|^\circ$ denotes the relative interior of $|\tau|$.   
The \emph{link} of $\sigma$ in $\K$ is defined by 
            $$\Lk{\sigma,\K} \coloneq \{\tau \in \K \colon \tau \cap \sigma = \emptyset, \tau \cup \sigma = \K\}.$$
One can also think of link as taking the boundary faces of simplices in the star.
    
A \emph{subcomplex} $A$ of an abstract simplicial complex $\K$ is a subset of $V (\K)$ and a subset of $S(\K)$ that itself satisfies the conditions of a simplicial complex. For a subcomplex $A$ of the abstract simplicial complex $\K$, the geometric realization $|A|$ is naturally a subcomplex of $|\K|$. A subcomplex $A$ of a simplicial complex $\K$ is \emph{full} if, whenever vertices $\{v_0,v_1,\dots,v_{\ell}\} \subset A$ and $[v_0,v_1,\dots,v_{\ell}]$ is a simplex of $\K$, then $[v_0,v_1,\dots,v_{\ell}]$ is a simplex of $A$.

\begin{definition}\label{Def_star}
    Let $\K$ be a simplicial complex and $A$ a subcomplex of $\K$. 
        The open star neighborhood of $A$ in $|\K|$ is defined as
            $$\operatorname{St}(A, \K) \coloneq \bigcup_{\tau \in A } \operatorname{St}(\tau,\K)=\bigcup_{v \in V(A)} \operatorname{St}(v, \K).$$
        We often denote $\operatorname{St}(A, \K)$ by $\operatorname{St}(A)$ when the simplicial complex is understood.   
\end{definition}

\begin{figure}
    \begin{tikzpicture}
        \draw[fill=black!10!white] (-.6,1.5)--(-.6,2.5)--(-2,2)--cycle;
        \draw[fill=black!10!white] (.5,1)--(-.6,2.5)--(1,2)--cycle;
        \draw[fill=black!10!white] (-.6,1.5)--(-.6,2.5)--(.5,1)--cycle;
        \draw[fill=black!10!white] (1.5,1)--(1,2)--(.5,1)--cycle;
        \draw[fill=black!10!white] (1.5,1)--(1,2)--(.5,1)--cycle;
        \draw[fill=black!10!white] (1.5,1)--(2,0)--(.5,1)--cycle;
        \draw[fill=teal!20!white] (0,.4)--(2,0)--(.5,1)--cycle;
        \draw[fill=teal!20!white] (0,-.3)--(0,.4)--(2,0)--cycle;
        \draw[fill=black!10!white] (0,-.3)--(1,-.5)--(2,0)--cycle;
        \draw[fill=black!10!white] (0,-.3)--(1,-.5)--(2,0)--cycle;
        \draw[fill=black!10!white] (0,-.3)--(1,-.5)--(0,-1.5)--cycle;
        \draw[fill=black!10!white] (0,-.3)--(-1.5,-1.2)--(0,-1.5)--cycle;
        \draw[fill=black!10!white] (0,-.3)--(-1.5,-1.2)--(-2.5,-.7)--cycle;
        \draw[fill=black!10!white] (0,-.3)--(-1,.6)--(-2.5,-.7)--cycle;
        \draw[fill=black!10!white] (-2.4,1)--(-1,.6)--(-2.5,-.7)--cycle;
        \draw[fill=teal!20!white] (0,-.3)--(-1,.6)--(0,.4)--cycle;
        \draw[fill=black!10!white] (-2.4,1)--(-2,2)--(-.6,1.5)--cycle;
        \draw[fill=black!10!white] (-2.4,1)--(-.6,1.5)--(-1,.6)--cycle;
        \draw[fill=black!10!white] (.5,1)--(-.6,1.5)--(-1,.6)--cycle;
        \draw[fill=teal!20!white] (.5,1)--(0,.4)--(-1,.6)--cycle;
        
        \draw [teal!50!white] (0,.4)--(-1,.6);
        \draw [teal!50!white] (0,.4)--(0,-.3);
        \draw [teal!50!white] (0,.4)--(2,0);
        \draw [teal!50!white] (0,.4)--(.5,1);
        
        \node at (0,-.3) {$\bullet$};
        \node at (1,-.5) {$\bullet$};
        \node at (1.5,1) {$\bullet$};
        \node at (1,2) {$\bullet$};
        \node at (-.6,1.5) {$\bullet$};
        \node at (.5,1) {$\bullet$};
        \node at (-.6,2.5) {$\bullet$};
        \node at (-1,.6) {$\bullet$};
        \node at (-2,2) {$\bullet$};
        \node at (-2.4,1) {$\bullet$};
        \node at (0,-1.5) {$\bullet$};
        \node at (-1.5,-1.2) {$\bullet$};
        \node at (0,.4) {{\color{teal}$\bullet$}};
        \node at (-2.5,-.7) {$\bullet$};
        \node at (2,0) {$\bullet$};
        \node at (0,-2) {(a)};
        \begin{scope}[xshift=150]
        \draw[fill=black!10!white] (-.6,1.5)--(-.6,2.5)--(-2,2)--cycle;
        \draw[fill=teal!20!white] (.5,1)--(-.6,2.5)--(1,2)--cycle;
        \draw[fill=teal!20!white] (-.6,1.5)--(-.6,2.5)--(.5,1)--cycle;
        \draw[fill=black!10!white] (1.5,1)--(1,2)--(.5,1)--cycle;
        \draw[fill=teal!20!white] (1.5,1)--(1,2)--(.5,1)--cycle;
        \draw[fill=teal!20!white] (1.5,1)--(2,0)--(.5,1)--cycle;
        \draw[fill=teal!20!white] (0,.4)--(2,0)--(.5,1)--cycle;
        \draw[fill=teal!20!white] (0,-.3)--(0,.4)--(2,0)--cycle;
        \draw[fill=black!10!white] (0,-.3)--(1,-.5)--(2,0)--cycle;
        \draw[fill=black!10!white] (0,-.3)--(1,-.5)--(2,0)--cycle;
        \draw[fill=black!10!white] (0,-.3)--(1,-.5)--(0,-1.5)--cycle;
        \draw[fill=black!10!white] (0,-.3)--(-1.5,-1.2)--(0,-1.5)--cycle;
        \draw[fill=black!10!white] (0,-.3)--(-1.5,-1.2)--(-2.5,-.7)--cycle;
        \draw[fill=teal!20!white] (0,-.3)--(-1,.6)--(-2.5,-.7)--cycle;
        \draw[fill=teal!20!white] (-2.4,1)--(-1,.6)--(-2.5,-.7)--cycle;
        \draw[fill=teal!20!white] (0,-.3)--(-1,.6)--(0,.4)--cycle;
        \draw[fill=black!10!white] (-2.4,1)--(-2,2)--(-.6,1.5)--cycle;
        \draw[fill=teal!20!white] (-2.4,1)--(-.6,1.5)--(-1,.6)--cycle;
        \draw[fill=teal!20!white] (.5,1)--(-.6,1.5)--(-1,.6)--cycle;
        \draw[fill=teal!70!white] (.5,1)--(0,.4)--(-1,.6)--cycle;
        
        \draw [thick,teal!70!white] (0,.4)--(-1,.6);
        \draw [teal!50!white] (0,.4)--(0,-.3);
        \draw [teal!50!white] (0,.4)--(2,0);
        \draw [thick,teal!70!white] (0,.4)--(.5,1);
        \draw [thick,teal!70!white] (-1,.6)--(.5,1);
        \draw [teal!50!white] (.5,1)--(2,0);
        \draw [teal!50!white] (.5,1)--(1.5,1);
        \draw [teal!50!white] (.5,1)--(1,2);
        \draw [teal!50!white] (.5,1)--(-.6,2.5);
        \draw [teal!50!white] (.5,1)--(-.6,1.5);
        \draw [teal!50!white] (-1,.6)--(-.6,1.5);
        \draw [teal!50!white] (-1,.6)--(-2.4,1);
        \draw [teal!50!white] (-1,.6)--(-2.5,-.7);
        \draw [teal!50!white] (-1,.6)--(0,-.3);
        
        \node at (0,-.3) {$\bullet$};
        \node at (1,-.5) {$\bullet$};
        \node at (1.5,1) {$\bullet$};
        \node at (1,2) {$\bullet$};
        \node at (-.6,1.5) {$\bullet$};
        \node at (.5,1) {{\color{teal}$\bullet$}};
        \node at (-.6,2.5) {$\bullet$};
        \node at (-1,.6) {{\color{teal}$\bullet$}};
        \node at (-2,2) {$\bullet$};
        \node at (-2.4,1) {$\bullet$};
        \node at (0,-1.5) {$\bullet$};
        \node at (-1.5,-1.2) {$\bullet$};
        \node at (0,.4) {{\color{teal}$\bullet$}};
        \node at (-2.5,-.7) {$\bullet$};
        \node at (2,0) {$\bullet$};
        \node at (0,-2) {(b)};
        \end{scope}
        \begin{scope}[xshift=300]
        \draw[fill=teal!20!white] (-.6,1.5)--(-.6,2.5)--(-2,2)--cycle;
        \draw[fill=teal!20!white] (.5,1)--(-.6,2.5)--(1,2)--cycle;
        \draw[fill=teal!20!white] (-.6,1.5)--(-.6,2.5)--(.5,1)--cycle;
        \draw[fill=black!10!white] (1.5,1)--(1,2)--(.5,1)--cycle;
        \draw[fill=teal!20!white] (1.5,1)--(1,2)--(.5,1)--cycle;
        \draw[fill=teal!20!white] (1.5,1)--(2,0)--(.5,1)--cycle;
        \draw[fill=teal!20!white] (0,.4)--(2,0)--(.5,1)--cycle;
        \draw[fill=teal!20!white] (0,-.3)--(0,.4)--(2,0)--cycle;
        \draw[fill=black!10!white] (0,-.3)--(1,-.5)--(2,0)--cycle;
        \draw[fill=black!10!white] (0,-.3)--(1,-.5)--(2,0)--cycle;
        \draw[fill=black!10!white] (0,-.3)--(1,-.5)--(0,-1.5)--cycle;
        \draw[fill=black!10!white] (0,-.3)--(-1.5,-1.2)--(0,-1.5)--cycle;
        \draw[fill=black!10!white] (0,-.3)--(-1.5,-1.2)--(-2.5,-.7)--cycle;
        \draw[fill=teal!20!white] (0,-.3)--(-1,.6)--(-2.5,-.7)--cycle;
        \draw[fill=teal!20!white] (-2.4,1)--(-1,.6)--(-2.5,-.7)--cycle;
        \draw[fill=teal!20!white] (0,-.3)--(-1,.6)--(0,.4)--cycle;
        \draw[fill=teal!20!white] (-2.4,1)--(-2,2)--(-.6,1.5)--cycle;
        \draw[fill=teal!20!white] (-2.4,1)--(-.6,1.5)--(-1,.6)--cycle;
        \draw[fill=teal!70!white] (.5,1)--(-.6,1.5)--(-1,.6)--cycle;
        \draw[fill=teal!70!white] (.5,1)--(0,.4)--(-1,.6)--cycle;
        
        \draw [thick,teal!70!white] (0,.4)--(-1,.6);
        \draw [teal!50!white] (0,.4)--(0,-.3);
        \draw [teal!50!white] (0,.4)--(2,0);
        \draw [thick,teal!70!white] (0,.4)--(.5,1);
        \draw [thick,teal!70!white] (-1,.6)--(.5,1);
        \draw [teal!50!white] (.5,1)--(2,0);
        \draw [teal!50!white] (.5,1)--(1.5,1);
        \draw [teal!50!white] (.5,1)--(1,2);
        \draw [teal!50!white] (.5,1)--(-.6,2.5);
        \draw [teal!50!white] (.5,1)--(-.6,1.5);
        \draw [teal!50!white] (-1,.6)--(-.6,1.5);
        \draw [teal!50!white] (-1,.6)--(-2.4,1);
        \draw [teal!50!white] (-1,.6)--(-2.5,-.7);
        \draw [teal!50!white] (-1,.6)--(0,-.3);
        \draw [teal!50!white] (-.6,1.5)--(-2.4,1);
        \draw [teal!50!white] (-.6,1.5)--(-.6,2.5);
        \draw [teal!50!white] (-.6,1.5)--(-2,2);
        
        \node at (0,-.3) {$\bullet$};
        \node at (1,-.5) {$\bullet$};
        \node at (1.5,1) {$\bullet$};
        \node at (1,2) {$\bullet$};
        \node at (-.6,1.5) {{\color{teal}$\bullet$}};
        \node at (.5,1) {{\color{teal}$\bullet$}};
        \node at (-.6,2.5) {$\bullet$};
        \node at (-1,.6) {{\color{teal}$\bullet$}};
        \node at (-2,2) {$\bullet$};
        \node at (-2.4,1) {$\bullet$};
        \node at (0,-1.5) {$\bullet$};
        \node at (-1.5,-1.2) {$\bullet$};
        \node at (0,.4) {{\color{teal}$\bullet$}};
        \node at (-2.5,-.7) {$\bullet$};
        \node at (2,0) {$\bullet$};
        \node at (0,-2) {(c)};
        \end{scope}
    \end{tikzpicture}
    \caption{(a) Star of a vertex, (b) Star of a simplex, and (c)Star of a subcomplex}
    \label{Fig_star}
\end{figure}
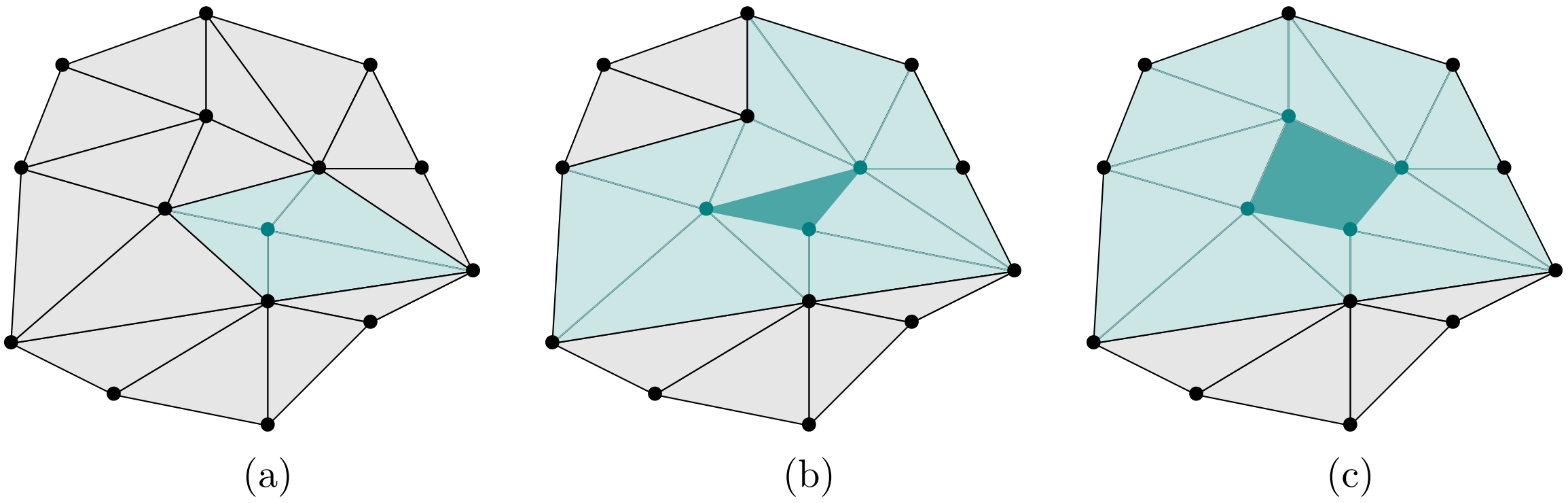

\end{mysubsection}


\begin{mysubsection}{Length space}
In this subsection, we briefly recall the notions of length space, geodesic space and Hopf-Rinow theorem. For details, one can go through \cite{BH99}.
Let $C_{\M})$ be a metric space. For the simplicity of notion we usually denote $d_{\M}$ by $d$ and $(\M,d)$ by $\M$ when the metric space is well understood. For a continuous path $\gamma \colon [a,b] \to \M$ in $\M$, the \emph{length} of $\gamma$ induced by the metric is denoted by $L_{d}(\gamma)$ and defined by
    $$L_{d}(\gamma) \coloneq \sup_{\mathcal{P}} \Big( \sum_{i=0}^{k-1} d(\gamma(t_i), \gamma(t_{i+1})) \Big)$$
where $\mathcal{P}=\{p_i\}_{i=0}^k$ is a partition of $[a,b]$, that is $a=p_0< p_1 < p_2 < \dots < p_{k-1} < p_k=b$.
For any two points $x_1,x_2 \in \M$, the \emph{induced length metric}, denoted by $d^L(x_1,x_2)$, is defined by 
    $$d^L(x_1,x_2) \coloneq \inf \{ 
    L_{d}(\gamma) ~|~ \gamma \colon [a,b] \to \M \text{ such that } \gamma(a)=x_1, \gamma(b)=x_2 \}.$$
Note that $d^L$ defines a metric on $\M$, although it may not be finite. The following definitions are due to Gromov\cite{Gromov81, Gromov87}.

\begin{definition}[Length space]
    A metric space $(\M,d)$ is called a \emph{length space} and its metric $d$ is \emph{length metric} if $d$ coincides with the induced length metric $d^L$.
\end{definition}

\begin{definition}
    Let $(\M,d)$ be a metric space. A \emph{geodesic} joining $x_1$ and $x_2$ is a map $\gamma \colon [a,b] \to \M$ such that $\gamma(a)=x_1$, $\gamma(b)=x_2$, and $d(\gamma(t), \gamma(t'))=|t-t'|$ for all $t,t' \in [a,b]$. A metric space $(\M,d)$ is called a \emph{geodesic space} if every two points of $\M$ are joined by a geodesic.
\end{definition}

Familiar examples of length space include Euclidean space, connected graphs with edge lengths, and even the punctured plane $\RR^2 \setminus \{(0,0)\}$. For non-examples, one can think of the unit circle with chordal distance or the sphere with straight-line tunneling distance. 
In the punctured plane, the distance between $(- 1,0) $ and $(1,0)$ is $2$, yet no path in the punctured plane achieves that length. This shows that length spaces need not be geodesic spaces. A theorem by Hopf-Rinow provides a sufficient condition (Theorem \ref{Th_Hopf Rinow}).

A length space $(\M,d)$ is called \emph{complete} if the underlying metric space is complete. A length space $(\M,d)$ is \emph{locally compact} if every point in $\M$ has a compact neighborhood. Now we recall the following well-known result.

\begin{theorem}[Hopf-Rinow]\label{Th_Hopf Rinow}
    If $(\M,d)$ be a complete and locally compact length space, then $(\M,d)$ is geodesic space.
\end{theorem}
\noindent As a consequence of Hopf-Rinow theorem, any two points in a geodesic space is connected by a length minimizing geodesic.

A subset $A$ of a length space $(\M,d)$ is called \emph{convex} if for any two points $a_1, a_2 \in A$, there exists unique shortest path joining $a_1$ and $a_2$ lies entirely in $A$. 

\end{mysubsection}


\begin{mysubsection}{Spaces of curvature bounded above}
Let $\kappa \in \RR$. The \emph{comparison space} $M_{\kappa}$ is the following spaces:
    \begin{enumerate}[(i)]
        \item for $\kappa>0$, the sphere of radius $\frac{1}{\sqrt{k}}$ in the Euclidean space $\RR^3$, equipped with the geodesic distance;

        \item for $\kappa=0$, the Euclidean plane $\RR^2$, equipped with the Euclidean distance;

        \item for $\kappa<0$, the hyperbolic plane $\mathbb{H}$ with its metric rescaled by the factor $\frac{1}{\sqrt{-\kappa}}$.
    \end{enumerate}
The \emph{diameter} of $M_{\kappa}$ is denoted by $D_{\kappa}$ and defined by 
    \begin{align*}
        D_{\kappa} \coloneq 
        \begin{cases}
            \infty \quad &\text{if } \kappa \leq 0,\\
            \frac{\pi}{\sqrt{\kappa}} \quad &\text{if } \kappa > 0.
        \end{cases}
    \end{align*}
For a metric space $\M$, by a \emph{geodesic triangle} $T(x,y,z)$ in $\M$, we mean three points $x,y,z \in \M$ together with geodesics connecting them pairwise. We can visualize the triangle $T(x,y,z)$ as a subspace of $\M$ by realizing the union of the images of its defining geodesics. 
By a \emph{comparison triangle} of $x,y,z$ in $M_{\kappa}$, we mean a triangle $T(\bar{x}, \bar{y}, \bar{z})$ in $M_{\kappa}$ with same pairwise distances. If the perimeter of the triangle is smaller than $2D_{\kappa}$, then the comparison triangle always exists and is unique up to isometry.
Note that we obtain a geodesic preserving map $T(\bar{x}, \bar{y}, \bar{z}) \to T(x,y,z)$ mapping $\bar{x} \to x$, $\bar{y} \to y$ and $\bar{z} \to z$. 

\begin{definition}\label{CBA_def}
    Let $\kappa \in \RR$. A metric space $\M$ is called a $\Ck$ \emph{space} if any two points of distance smaller than $D_{\kappa}$ are connected by a geodesic, and the map $T(\bar{x}, \bar{y}, \bar{z}) \to T(x,y,z)$ is $1$-Lipschitz for every triangle $T(x,y,z)$ of perimeter smaller than $2D_{\kappa}$. 
    
    We call a metric space $\M$ is of \emph{curvature bounded above by} $\kappa$ if every point $x \in \M$ admits a neighborhood that is $\Ck$. For simplicity, we say $\M$ is a $\ck$ \emph{space}.
\end{definition}

\begin{figure}
    \begin{tikzpicture}[scale=.8]
        \node at (-1,0) {$\bullet$};
        \node at (1,0) {$\bullet$};
        \node at (0,1.73) {$\bullet$};
        \draw (-1,0)to[bend left=15](1,0);
        \draw (-1,0)to[bend right=15](0,1.73);
        \draw (1,0)to[bend left=15](0,1.73);

        \begin{scope}[xshift=200]
        \node at (-1,0) {$\bullet$};
        \node at (1,0) {$\bullet$};
        \node at (0,1.73) {$\bullet$};
        \draw (-1,0)--(1,0);
        \draw (-1,0)--(0,1.73);
        \draw (1,0)--(0,1.73);
        \end{scope}

        \begin{scope}[xshift=400]
        \node at (-1,0) {$\bullet$};
        \node at (1,0) {$\bullet$};
        \node at (0,1.73) {$\bullet$};
        \draw (-1,0)to[bend left=-15](1,0);
        \draw (-1,0)to[bend right=-15](0,1.73);
        \draw (1,0)to[bend left=-15](0,1.73);
        \end{scope}
    \end{tikzpicture}
    \caption{Equilateral triangles in $\Ck$ spaces where $\kappa<0$, $\kappa=0$ and $\kappa>0$ respectively.}
    \label{Fig_triangles in cat(k)}
\end{figure}
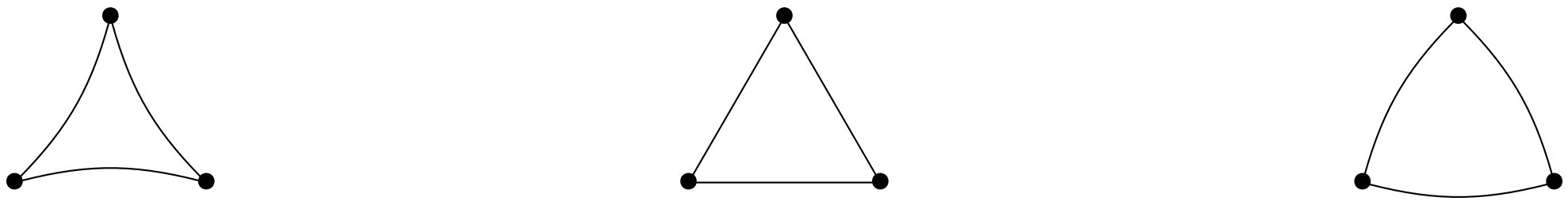

In Figure \ref{Fig_triangles in cat(k)}, we illustrate how an equilateral triangle would look like in $\Ck$ spaces for various $\kappa$.
Some well-known example of $\ck$ includes closed Riemannian manifolds, locally-finite metric graphs and various stratified spaces.

\begin{remark}
    Any convex subset of a $\Ck$ space is also a $\Ck$ space.
\end{remark}

Since the classical Hausmann and Latschev's theorem is for closed Riemannian manifold, we recall the notion briefly.
A Riemannian manifold is a smooth manifold $\M$ equipped with a Riemannian metric, which assigns a smoothly varying positive-definite inner product to each tangent space of $\M$. The Riemannian metric provides a notion of length for piecewise smooth curves and thereby induces a distance function on $\M$, defined as the infimum of the lengths of all piecewise smooth curves joining a given pair of points. 

Now we recall the notions of convexity radius. Though Hausmann defined it in the context of Riemannian Manifolds\cite{HM95}, it can be extended for length spaces.  
Let $(\M,d_{\M})$ be a compact length space with curvature bounded above by $\kappa$ with the distance $d_{\mathcal M}$, defined by
    $$d_{\mathcal M}(x,y)
    \coloneq
    \inf \{
    \ell(\gamma)\mid
    \gamma \text{ is a curve in }\mathcal M
    \text{ joining }x\text{ and }y
    \},$$
where $\ell(\gamma)$ denotes the length of $\gamma$. Recall that a subset $A \subseteq \mathcal M$ is called geodesically convex (or simply convex) if, for every pair of points $x,y \in A$, there exists a minimizing geodesic segment $\gamma_{xy}$ joining $x$ and $y$ such that $\gamma_{xy}([0,1]) \subseteq A$.
The convexity radius of $\M$ is defined by
    \begin{equation}\label{Eq_convexity radius}
    \rho (\M) \coloneq \inf_{x \in \M} \sup \{ r \geq 0 |  B_{\M}(x,s) \text{ is convex for all } 0< s <r \},
    \end{equation}
where $B_{\M}(x,s)$ is a ball of radius $s$ centered at $x$ in $\M$. A metric ball in $\ck$ is always convex for a sufficiently small radius (see \cite[Lemma 3.4]{Ballmann25}). As a consequence, if $\M$ is a compact $\ck$ space, then $\rho(\M)$ is positive.

In \cite{Majhi25}, for a compact length space $\M$ with curvature bounded above by $\kappa$, the author introduce the following notion
    \begin{myeq}\label{Eq_condition number}
    \Delta(\M) \coloneq 
    \begin{cases}
        \rho(\M), \quad &\text{if } \kappa \leq 0\\
        \min \Big\{ \rho(\M), \frac{\pi}{4 \sqrt{\kappa}} \Big\}, \quad &\text{if } \kappa > 0,
    \end{cases}
    \end{myeq}
and called the quantity $\frac{1}{\Delta(\M)}$ the \emph{condition number} of $\M$. We use the same notation.

\begin{remark}
    If we consider an isometric action of a finite group $G$ on $\M$, these quantities doesn't change under the $G$ action. 
\end{remark} 
\end{mysubsection}


\begin{mysubsection}{Circumcenter}
Let $\M$ be a manifold with a metric $d_{\M}$ and $A$ be a subset of $\M$. The diameter of $A$ in $M$, denoted by $\mbox{diam}_{\M}(A)$, is defined by the supremum of the pairwise distances in $A$, that is 
    $$\mbox{diam}_{\M}(A) \coloneq \sup_{a_1, a_2 \in A} d_{\M}(a_1,a_2).$$
Let $A$ be a bounded subset of $\M$, i.e.  $\mbox{diam}_{\M}(A)$ is finite. The \emph{circumradius} of $A$ in $\M$ is defined by 
    $$\mathfrak{r}(A) \coloneq \inf_{x \in \M} \Big( \sup_{a \in A} d_{\M}(a,x) \Big).$$
\begin{definition}[circumcenter]
    A point $x \in \M$ satisfying $\mathfrak{r}(A)=\sup_{a \in A} d_{\M}(a,x)$ is called a \emph{circumcenter} of $A$ which is denoted by $\Theta(A)$.
\end{definition}
The existence of a circumcenter is not guaranteed in general, let alone its uniqueness. When $\M$ is an Euclidean space, the circumcenter exists uniquely. Moreover, for a compact subset $A$ of $\RR^n$, the classical Jung's theorem \cite[Theorem 2.6]{Danzer63} states that $$\mathfrak{r}(A) \leq \sqrt{\frac{n}{2(n+1)}} \mbox{diam}_{\M}(A).$$
Dekster\cite{Dekster85,Dekster95,Dekster97} further extended these results for compact subsets of Riemannian manifolds with constant sectional curvatures and Alexandrov spaces of curvature bounded above. In \cite{DD96}, the authors explored two versions of Jung's theorem in metric spaces of curvature bounded above.
Lang--Schroeder\cite{LS97} provides a generalized version of Jung's theorem for $\Ck$ spaces which is more relevant to our case. In particular, their result applies to arbitary non-empty bounded subsets. we recall this below.

\begin{theorem}[Generalized Jung's Theorem for bounded subset {\cite[Theorem B]{LS97}}]\label{Gen. Jung's for bounded subset}
   Let $\M$ be a complete $\Ck$ space with a non-empty bounded subset of $A$. If $\kappa>0$ assume that the circumradius satisfies $\mathfrak{r}(A) < \frac{\pi}{2\sqrt{\kappa}}$. Then there is a unique circumcenter $\Theta(A)$ in $\M$.
\end{theorem}

Komendarczyk–Majhi–Tran \cite[Lemma 3.4]{KMT26} proved a corresponding result for finite subsets of compact spaces with curvature bounded above by $\kappa$, using the finite-subset version of the generalized Jung's theorem in \cite[Theorem A]{LS97}. However, the version of the generalized Jung's theorem (Theorem~\ref{Gen. Jung's for bounded subset}) applies to arbitrary non-empty bounded subsets. This allows us to extend \cite[Lemma 3.4]{KMT26} by removing the finiteness assumption and proving the existence of a unique circumcenter for arbitrary non-empty subsets satisfying the same diameter bound.

\begin{lemma}\label{Unique circumcenter}
    Let $\M$ be a compact metric space with curvature bounded above by $\kappa$. Let $A$ be a non empty bounded subset of $\M$ with $\dm{A} < \Delta(\M)$. Then $A$ has unique circumcenter $\Theta(A)$ in $\M$. 
\end{lemma}

\begin{proof}
    Let $x \in A$. Since $\M$ is compact, the closed ball  $\overline{B(x,\dm{A})}$ contains $A$ and is again compact. We claim that, $\overline{B(x,\dm{A})}$ is a $\Ck$ space. It follows from Theorem \ref{Th_Hopf Rinow} that $\M$ is a geodesic space. Observe that, $0 \leq \mathfrak{r}(A) \leq \dm{A} < \Delta(\M) \leq \frac{\pi}{4\sqrt{k}}$. Hence, from \cite[Corollary 4.12]{BH99} it follows that $\overline{B(x,\dm{A})}$ is a $\Ck$ space. Therefore, using Theorem \ref{Gen. Jung's for bounded subset} we can claim that $A$ has a unique circumcenter in $\overline{B(x,\dm{A})}$, in particular in $\M$.
\end{proof}

\end{mysubsection}


\begin{mysubsection}{Equivariant nerve lemma}\label{Eq_nerve lemma}
Let $X$ be a topological space and $\mathcal{U}=\{U_i\}_{i\in \Lambda}$ an open cover of $X$. The \emph{nerve} of $\mathcal{U}$, denoted by $\nrv(\mathcal{U})$, is the abstract simplicial complex whose vertex set is $\Lambda$, and whose simplices are the finite subsets $\{i_0,\ldots,i_k\}\subseteq \Lambda$ such that
    $$U_{i_0}\cap U_{i_1}\cap\cdots\cap U_{i_k}\neq \emptyset.$$
The geometric realization of $\nrv(\mathcal{U})$ is denoted by $|\nrv(\mathcal{U})|$. Let $G$ be a finite group and $X$ a paracompact $G$-topological space with a $G$-\emph{invariant open cover} $\mathcal{U} \coloneq\{U_i\}_{i \in \Lambda}$, that is $G$ acts on the index set $\Lambda$.
This induces a simplicial $G$-action on $\nrv(\mathcal{U})$ which maps $U_{\sigma} \coloneq \bigcap_{\ell=0}^k U_{i_{\ell}}$ to $U_{g\sigma} \coloneq \bigcap_{\ell=0}^k U_{gi_{\ell}}$. We denote $\nrv(\mathcal{U})$ with this $G$-action by $\Nrv(\mathcal{U})$.
Let $G_{\sigma}$ be the stabilizer of $\sigma$. Note that $U_{\sigma}$ is $G_{\sigma}$-invariant subspace of $X$, i.e., we can think $U_{\sigma}$ as a $G_{\sigma}$-space. The intersection $U_{\sigma}$ is called $G_{\sigma}$-\emph{contractible} if it is $G_{\sigma}$-homotopy equivalent to a point. 

\begin{definition}[Equivariant good cover]
    Let $G$ be a finite group acting on a space $X$ and $\mathcal{U}$ a $G$-invariant open cover of $X$. If $U_{\sigma}$ is $G_{\sigma}$-contractible for every $\sigma \in \Nrv(\mathcal{U})$, then $\mathcal{U}$ is called an \emph{equivariant good cover} of $X$.
\end{definition}
\noindent In the following, we recall the equivariant nerve lemma from \cite[Proposition 6.3]{LM26} which is an useful tool for our article. One can find some other versions of equivariant nerve lemma in \cite{Yang14,GG24}.

\begin{lemma}[Equivariant nerve lemma]
    Let $G$ be a finite group, $X$ a paracompact $G$-space and $\mathcal{U}$ an equivariant good cover of $X$. Then $X$ and $|\Nrv(\mathcal{U})|$ are $G$-homotopy equivalent.
\end{lemma}

\end{mysubsection}


\section{Equivariant Hausmann Theorem}\label{Sec_equiv Hausmann Thm} 

In this section, our main focus is to establish an equivariant version of Hausmann Theorem. To prove the non-equivariant version, Hausmann\cite[Section 3]{HM95} uses a quantity $r(\M)$ that differs slightly from $\rho(\M)$. This quantity satisfies the three conditions. 
Replacing $r(M)$ with $\rho(\M)$ does not affect the validity of Hausmann's result, since the implications derived from these three conditions remain valid. Although Hausmann stated his result for the Riemannian manifold, all the definitions and results involved extend equally well to length spaces. 
A version of the Hausmann theorem for compact spaces with curvature bounded above by $\kappa$ was mentioned in \cite[Theorem 3.2]{KMT26}. In our paper, we prove an equivariant version of Hausmann theorem for Vietoris-Rips complexes on compact $\operatorname{CBA}(\kappa)$ spaces. Since a compact connected Riemannian manifold is also a $\operatorname{CBA}(\kappa)$ space for some $\kappa$, our result provides an equivariant extension of Hausmann's theorem.

\v{Z}iga Virk, in his paper \cite[Theorem 4.4]{ZV21}, provides a short proof of the Haussmann theorem for Riemannian manifolds using \emph{Dowker duality}. Our proof extends this to the equivariant setting. However, several categorical generalizations of Dowker duality have already been discussed in  \cite{ZV21, CM18, BFS23}. For this reason, we do not pursue a separate formulation or proof of equivariant Dowker duality here. We also note that another equivariant version of the Hausmann theorem for Vietoris–Rips metric thickenings was proved in \cite[Theorem 4]{LM26}, as an equivariant analogue of \cite[Theorem 4.2]{AAF18}.

The following proposition is geometric and allows us to replace sufficiently small subsets by open geodesically convex neighborhoods without increasing their diameter. The idea of the proof is inspired by the argument in \cite[Proposition 4.9]{ZV21}. 

\begin{proposition} \label{existence of open convex subset}
    Let $\M$ be a length space and $0<r<\rho(\M)$. Then for any $A\subset\M$ with $\dm{A}<r$ there exists an open convex subset containing $A$ with a diameter smaller than $r$. 
\end{proposition}

\begin{proof}
We construct the required set iteratively. Let $A_0= A$ and $\dm{A_0}= \delta<r$. Define $A'_0$ as the traces of geodesic segments whose endpoints lie inside $A_0$. Now we show that $\dm{A'_0} \leq \delta$. Let $c\in A_0$. We first show that for any $p\in A'_0, d(c,p)\leq \delta$. Consider $p$ lies on the geodesic $\gamma_{xy}$ for some $x,y\in A_0$. Since $\dm{A_0}=\delta$, we have $d(c,x)\leq \delta$ as well as $d(c,y) \leq \delta$. Since $\delta<r<\rho(\M)$, we have the ball $\bar{B}(c,\delta)$ is convex and contains $x$ and $y$. Hence, the whole geodesic segment $\gamma_{xy}$ lies entirely inside the ball. Therefore, $p\in \bar{B}(c,\delta)$. Hence, $d(c,p)\leq \delta$. Now take any two points $p,q \in A'_0$. We will show $d(p,q)\leq \delta$. Assume that $q$ lies on the geodesic segment $\gamma_{st}$ for $s,t \in A_0$. It follows from the preceding claim that $d(p,s)\leq \delta$ and $d(p,t) \leq \delta$. Hence $s,t \in \bar{B}(p,\delta)$ and the ball is convex. Therefore, the geodesic segment entirely lies inside the ball $\bar{B}(p,\delta)$. Hence $q\in \bar{B}(p,\delta)$ and $d(p,q)\leq \delta$. Therefore $\dm{A'_0}\leq \delta$. For each $i \in \mathbb{N}$ define $A_i$ to be the open $2^{-i-1}\epsilon$ neighborhood of $A'_{i-1}$, where $\epsilon$ is choosen so that $\delta + \epsilon < r$(in particular take $\epsilon = (r - \delta
    )/2$). In other words,
        $$A_i \coloneq \{x \in \M \mid d(x,A'_{i-1}) < 2^{-i-1}\epsilon\}.$$
    Note that,
        $$\begin{aligned}
            \dm{A_i} & \leq \dm{A'_{i-1}} + 2^{-i}\epsilon \\
            & \leq \dm{A_0}+(1-2^{-i})\epsilon \\
            & = \delta + \epsilon - 2^{-i}\epsilon < r.
        \end{aligned}$$
    Define $A'_i$ as the union of traces of all unique geodesics whose endpoints lie in $A_i$. Again, by the similar argument described above, we get that $\dm{A'_i} \leq \dm{A_i} < r$. Therefore $A_\infty = \cup_{i \in \mathbb{N}} A_i = \cup_{i \in \mathbb{N}} A'_i$ is our required open convex subset.

\end{proof}

\begin{remark}\label{equivariant cover}
    Let $\Mg$ be a length space equipped with an isometric group action of a finite group $G$ and let $0<r< \rho(\Mg)$. The preceding proposition gives an open geodesically convex set $U_\sigma \coloneq  \sigma_\infty$ for every subset of $\sigma \subset \Mg$ with $\dm\sigma <r$. Hence
        $$\mathcal{U}=\big\{U_\sigma \mid \sigma \subset \Mg , |\sigma| <\infty , \dm{\sigma}<r \big\}$$
    is an open cover of $\Mg$. To apply equivariant nerve theorem we need this cover $\mathcal{U}$ to be $G$-invariant. More precisely, for every $g\in G$, we need $g.U_\sigma$ should be equal to $U_{g.\sigma}$. The set $\sigma_\infty$ is constructed by the iterative procedure of the proposition, with $\epsilon_\sigma = (r - \dm{\sigma})/2$ chosen canonically. Since $G$ acts by isometries, $\dm{g\sigma}= \dm{\sigma}$, hence $\epsilon_{g\sigma} = \epsilon_\sigma$. Moreover, isometries send geodesic segments to geodesic segments and open neighborhoods to open neighborhoods, so the iterative construction satisfies $g \cdot (\sigma_\infty)= (g\sigma)_\infty$. Therefore, $U_{g\sigma} =gU_\sigma$ for all $g \in G$ and all finite $\sigma$ with $\dm{\sigma} <r$. Thus, $\mathcal{U}$ is a $G$-invariant good cover of $\Mg$, as required.    
\end{remark}

To construct a suitable $G$-invariant open cover of $|\vr~(\Mg,r)|$, we use the following lemma. It allows us to enlarge a $G$-invariant family of full subcomplexes to a $G$-invariant family of open neighborhoods while preserving the non-empty intersection pattern of the family. Moreover, the intersections of these open neighborhoods equivariantly deformation retract onto the corresponding intersections of the original subcomplexes. This property will be useful in applying the equivariant nerve theorem while proving the Hausmann Theorem.

\begin{lemma}\label{existence of equivariant Star neighbourhood}
    Let $\K$ be a simplicial complex with a simplicial action of a finite group $G$. Assume that $\{\K_\alpha\}_{\alpha \in \Lambda}$ is a $G$- invariant family of full subcomplexes of $\K$. Then there exists a $G$-invariant family of open neighborhoods $\{\K'_\alpha\}_{\alpha\in \Lambda}$ in $|\K|$ satisfying the following conditions:
    \begin{enumerate}[(a)]
        \item $|\K_\alpha| \subset \K'_\alpha$ for all $\alpha \in \Lambda$
        \item For any finite subset $A \subset\Lambda$, $\bigcap_{\alpha \in A}\K'_\alpha \neq \varnothing$ if and only if $\bigcap_{\alpha \in A}\K_\alpha \neq \varnothing$.
        \item $\bigcap_{\alpha \in A}\K'_{\alpha}$ deformation retracts onto $\bigcap_{\alpha \in A}|\K_{\alpha}|$, $G_A$-equivariantly, where $G_A=\{g \in G \mid g \cdot A= A\}$ is the stabilizer of $A$.
    \end{enumerate}
\end{lemma}

\begin{proof}
    (a) Consider $\K'_\alpha = \operatorname{St}(\K_\alpha)$ in $\operatorname{sd}(\K)$, that means $\K'_\alpha = \operatorname{St}(\K_\alpha,\operatorname{sd}(\K))$ (see Definition \ref{Def_star}). Let $x \in |\K_\alpha|$, then $x$ lies in the interior of some subdivided simplex $|\tau|$ that is entirely contained in $|\K_\alpha|$. Thus $x \in \K'_\alpha$, providing $|\K_\alpha| \subset \K'_\alpha$. Therefore, $\{\K'_\alpha\}$ is a collection of open neighborhoods containing $\{|\K_\alpha|\}$. 
    
    (b) The simplicial action of $G$ on $\K$ naturally extends to the $\operatorname{sd}(\K)$. Hence, for any $g \in G$, the geometric realization of $g \cdot \tau$ is $g \cdot |\tau|$, and $g \cdot \operatorname{int}(|\tau|) = \operatorname{int}(g \cdot |\tau|)$. Moreover, the collection $\{\K_\alpha\}$ is $G$-invariant, so we obtain $g \cdot \K'_\alpha = \K'_{g\alpha}$. Thus, the open cover $\{\K'_\alpha\}$ is $G$- invariant.

    We now claim that for any finite subset $A \subset \Lambda$, the following holds: 
    \begin{myeq}
        \bigcap_{\alpha \in A} \operatorname{St}(\K_\alpha) =  \operatorname{St}(\bigcap_{\alpha \in A} \K_\alpha).
    \end{myeq}
    Since, $\bigcap_{\alpha \in A} \K_\alpha \subset \K_\alpha$, it follows that $\operatorname{St}(\bigcap_{\alpha \in A} \K_\alpha) \subset \operatorname{St}(\K_\alpha)$ for all $\alpha \in A$. For the converse part, let $x \in \bigcap_{\alpha \in A} \operatorname{St}(\K_\alpha)$. The point $x$ lies in the interior of a unique simplex $\tau \in \operatorname{sd}(\K)$. It follows from the definition of subdivision that $\tau$ corresponds to a strictly nested chain of faces $\tau_{\alpha_0} \subset \tau_{\alpha_1} \subset \dots \subset \tau_{\alpha_p}$ of $\K$. The vertices of $\tau$ are the barycenters $b_{\tau _{\alpha_0}}, b_{\tau _{\alpha_1}}, \dots , b_{\tau _{\alpha_p}}$. Since $x \in \operatorname{int}(\tau)$ and also, $x \in \operatorname{St}(\K_\alpha)$ for all $\alpha \in A$, the definition of open star neighborhood implies $\tau \cap \K_\alpha \neq \varnothing$ for all $\alpha \in A$. Moreover, each $\K_\alpha$ is a subcomplex, thus at least one of the vertices of $\tau$ lies in $\K_\alpha$. Hence, for each $\alpha$ there is some index $\alpha_j$ such that $\tau_{\alpha_j} \subset \K_\alpha$. Take $i= \operatorname{min}\{\alpha_j \mid \tau_{\alpha_j} \subset \K_\alpha\}$. As the chain is nested, $\tau_i \subset \K_\alpha$ for all $\alpha \in A$. Hence, $\tau_i \subset \bigcap_{\alpha \in A} \K_\alpha$ and $b_{\tau_i} \in \bigcap_{\alpha \in A}\K_\alpha$. Therefore, $\tau \cap (\bigcap_{\alpha \in A}\K_\alpha) \neq \varnothing$ and $x \in \operatorname{St}(\bigcap_{\alpha \in \Lambda} \K_\alpha)$. This proves the claim. Consequently, $\bigcap_{a \in A}\K'_\alpha \neq \varnothing$ if and only if $\bigcap_{a \in A}\K_\alpha \neq \varnothing$.

    (c) Let $I = \bigcap_{a\in \Lambda} \K_\alpha$ and $I'= \operatorname{St}(I) = \bigcap_{\alpha \in A} \K'_\alpha$. We define a projection map $r_I \colon I' \to |I|$. For $x \in I'$ lying in the interior of a unique simplex $\tau \in \operatorname{sd}(\K)$, we write $x$ as 
        $$x = \sum_{v \in V(\tau)}\lambda_v v, \lambda_v >0$$
    where $V(\tau)$ is the set of vertices of $\tau$. Let $V_I(\tau) = V(\tau) \cap |I|$. This set is nonempty because $\tau$ intersects $|I|$. Define,
        \begin{myeq}
            r_I(x) =\frac{\sum_{v \in V_I(\tau)} \lambda_v v}{\sum_{v \in V_I(\tau)} \lambda_v} \in |I|. 
        \end{myeq}
    
    \noindent This maps $x$ continuously to the face of $\tau$ spanned by the vertices lying in $I$. We now define the homotopy $F_I \colon I' \times[0,1] \to I'$ by:
        \begin{myeq}
            F_I(x,t) = (1-t)x +t r_I(x).
         \end{myeq}
\noindent Since $|\tau|$ is convex, $F_I(x,t)$ lies inside $\operatorname{int}(|\tau|)$ for $t\in [0,1)$ and for $t=1$ it lies in $|I|$. Thus, the image of $F_I$ lies inside $I'$, and it fixes $|I|$ pointwise. Hence, $F_I$ is a deformation retraction of $I'$ onto $|I|$. We now show the deformation retraction is $ G_A$-equivariant. Let $g \in G_A$, it therefore preserves $I$. Since $g$ acts simplicially on the barycentric coordinates, it preserves the subset $V_I(\tau)$. Thus, $g\cdot r_I(x) = r_I(g \cdot x)$ for all $x \in I'$.  This implies 
        $$g \cdot F_I(x,t) = F_I(g \cdot x,t),$$
proving that the deformation retraction is $G_A$-equivariant.
\end{proof}

We conclude this section by proving equivariant Hausmann theorem.

\begin{theorem}[Equivariant Hausmann Theorem]\label{Equivariant Hausmann Theorem}
Let $\Mg$ be a compact length space with curvature bounded above by $\kappa$ and $G$ be a finite group acting on it isometrically. Then, for any $0< r < \Delta(\Mg)$, we have a $G$-homotopy equivalence 
    $$ |\vr~(\Mg, r)| \simeq_G \Mg.$$ 
\end{theorem}

\begin{proof}
We obtain a $G$-invariant cover of $\Mg$ from Remark \ref{equivariant cover}, while Lemma \ref{existence of equivariant Star neighbourhood} provides a $G$-invariant cover for $|\vr~(\Mg,r)|$ with the same nerve. Applying the equivariant nerve lemma to these two covers yields our desired result. 

Let $\sigma \subset \Mg$ be a finite subset of diameter less than $r$. We get an open geodesically convex set $U_\sigma$ containing $\sigma$ by Proposition \ref{existence of open convex subset}, and also from Remark \ref{equivariant cover} we get an $G$-invariant open cover of $\Mg$
        $$\mathcal{U}=\big\{U_\sigma \mid \sigma \subset \Mg , |\sigma| <\infty , \dm{\sigma}<r \big\}.$$
\noindent We apply the equivariant nerve theorem to $\mathcal{U}$. For this purpose, we need to show that $\mathcal{U}$ is an equivariant good cover, see \cite[Proposition 6.3]{LM26}. Let $\Gamma =\{U_{\sigma_0}, U_{\sigma_1}, \dots, U_{\sigma_k}\}$ be a $k$-simplex in $N(\mathcal{U})$. Since $\dm{U_{\sigma_i}} < r < \rho(\Mg)$ for each $i$, each $U_{\sigma_i}$ is convex and so is their intersection. Consider the subgroup $G_\Gamma=\{h\in G \mid h \cdot \Gamma = \Gamma \} \leq G$. By construction, $\mathcal{U}$ is a $G$-invariant cover. Now for any $h \in G_\Gamma$, we have 
        $$h \cdot \bigcap\limits_{i=0}^k U_{\sigma_i} = \bigcap\limits_{i=0}^k h \cdot U_{\sigma_i} = \bigcap\limits_{i=0}^k U_{h\sigma_i}= \bigcap\limits_{i=0}^k U_{\sigma_i}.$$
Therefore, $I_\Gamma=\bigcap_{i=0}^{k} U_{\sigma_i} $ is invariant under the action of $G_\Gamma$. We now show that $I_\Gamma$ is $G_\Gamma$-contractable. To show this, we first show that there exists a point $p \in I_\Gamma$ such that $h \cdot p=p$ for all $h\in G_\Gamma$. Since $I_\Gamma \neq \varnothing$, choose a point $p \in I_\Gamma$. Consider the $G_\Gamma$ orbit, $O_{G_\Gamma}(p) = \{h\cdot p \mid h \in G_\Gamma\}$. The $G_\Gamma$ invariance of $I_\Gamma$ ensures that $O_{G_\Gamma}(p) \subseteq I_\Gamma$. Consequently, $\dm{O_{G_\Gamma}(p)}<\rho(\Mg)$. It follows from Lemma Unique circumcenter that $O_{G_\Gamma}(p)$ has a unique circumcenter, which we denote by $p'$. Since $O_{G_\Gamma}(p)$ is $G_\Gamma$-invariant and the circumcenter is unique, $p'$ is fixed under the action of $G_\Gamma$. We now define the homotopy as follows
    $$F\colon I_\Gamma \times [0,1] \to I_\Gamma, \text{given by } F(x,t)= \gamma_{x,p'}(t),$$
where $\gamma_{x,p'}$ is the unique geodesic from $x$ to $p'$ in $\Mg$. Since $I_\Gamma$ is convex, $F$ is well-defined and continuous. The action of $G_\Gamma$ on the interval $[0,1]$ is trivial. 
Hence, 
    $$F(h\cdot(x,t))= \gamma_{hx,hp'}(t) = h\cdot\gamma_{x,p'}(t) = h\cdot F(x,t).$$ 
So, the homotopy map $F$ is $G_\Gamma$-invariant. Therefore, the collection $\mathcal{U}$ is $G_\Gamma$ contractible. Then by the equivariant nerve theorem \cite[Proposition 6.3]{LM26}, we have
    $$|N(\mathcal{U})| \simeq_G \M_G.$$ 
    
Now we will show that $|N(\mathcal{U})| \simeq_G |\vr~(\Mg,r)|$. Recall that the vertices of $\vr~(\Mg,r)$ are the points on $\Mg$, and a finite set $\sigma=\{x_0, x_1, \dots x_n\} \subset \Mg$ spans a $k$-simplex in $\vr~(\Mg,r)$ if and only if $\dm{\sigma}<r$. Since $G$ acts on $\Mg$  isometrically, $\sigma=\{x_0, x_1, \dots x_n\} \subset \Mg$ is simplex in $\vr~(\Mg,r)$ if and only if $g\sigma=\{gx_0, gx_1, \dots gx_n\}$ is so. Hence, $G$ acts  simplicially on $\vr~(\Mg,r)$. Let $K_\sigma$ be the full subcomplex of $\vr~(\Mg,r)$ spanned by the vertices in $U_\sigma$ (i.e., each finite subset of $U_\sigma$ is a simplex in $K_\sigma$) whose geometric realization $|K_\sigma|$ is a contractible subspace of $|\vr~(\Mg,r)|$. Consider the collection,
    $$K=\{|K_\sigma| \mid \sigma\subset \Mg , |\sigma|< \infty, \dm{\sigma}<r\}.$$
This collection is $G$-invariant cover of $|\vr~(\Mg,r)|$ as $g\cdot K_\sigma$ is the full contractible subcomplex spanned by the vertices of $g.U_\sigma= U_{g\sigma}$. Each $|K_\sigma|$ is closed, but we need an open cover of $|\vr~(\Mg,r)|$ to use the equivariant nerve theorem. Let
    $$K'=\{K'_\sigma \mid \sigma\subset \Mg , |\sigma|< \infty, \dm{\sigma}<r\}$$
be the collection of open star neighborhoods containing each $|K_\sigma|$ as shown in Lemma \ref{existence of equivariant Star neighbourhood}. This collection is $G$-invariant and satisfy $\bigcap_{i=0}^s K_{\sigma_i} \neq \varnothing$ if and only if $\bigcap_{i=0}^s K'_{\sigma_i} \neq \varnothing$.
It remains to show $K'$ is an equivariant good cover. Let $\K' = \{K'_{\sigma_0}, K'_{\sigma_1}, \dots ,K'_{\sigma_k}\}$ be a $k$- simplex in $N(K')$. We will show $I'_{\K'} = K'_{\sigma_0} \cap K'_{\sigma_1} \cap \dots \cap K'_{\sigma_k}$ is $G_{\K'}$-contractible for any such $\K' \in N(K')$, where $G_{\K'}=\{g \in G \mid g\cdot\K' =\K'\}$.  
It follows from Lemma \ref{existence of equivariant Star neighbourhood} that the open thickenings $I'_{\K'}$ deformation retracts $G_{\K'}$-equivariantly to the closed complexes $I_{\K'}= K_{\sigma_0} \cap K_{\sigma_1} \cap \dots \cap K_{\sigma_k}$. So it is enough to show $I_{\K'}$ is $G_{\K'}$-equivariantly contractible. It follows from the  definition of $K_\sigma$'s that, $I_{\K'}$ is the full subcomplex of $\vr~(\Mg,r)$, spanned by the vertices lie in $I_\Gamma= U_{\sigma_0} \cap U_{\sigma_1} \cap \dots \cap U_{\sigma_k} \subset \Mg$. Since each $U_{\sigma_i}$ is open geodesically convex and has $\dm{U_{\sigma_i}}<r$ so is their intersection $I_\Gamma$. Furthermore, since $G_{\K'}$ stabilizes the collection of indices, we have $g\cdot I_\Gamma = I_\Gamma$ for all $g \in G_{\K'}$. Now similarly as above we get a point $q' \in I_\Gamma$ such that $h\cdot q'=q', \forall h \in G_{\K'}$ and a $G_{\K'}$-equivariant homotopy $F_1 \colon I_\Gamma \times [0,1] \to I_\Gamma$ defined as $F_1(y,t)= \gamma_{y,q'}(t)$, where $\gamma_{y,q'}$ is the unique geodesic from $y$ to $q'$ inside $I_\Gamma$. Thus, $I_\Gamma$ is $G_{\K'}$-equivariantly contractible to the point $q'$. Take any simplex $\Delta=\{y_0,y_1, \dots ,y_m\} \subset I_{\K'}$. Its vertices lie in $I_\Gamma$. Applying the homotopy $F_1$ to each vertex simultaneously, we get
    $$\mathfrak{F}_t =\{F_1(y_0,t),F_1(y_1,t), \dots, F_1(y_m,t)\}.$$
We now verify that each $\mathfrak{F}_t$ is a simplex in $\vr~(\Mg,r)$ for every $t$. Since each $\dm{U_{\sigma_i}}<r$ for each $i$, we have $\dm{I_\Gamma}<r$. The homotopy $F_1$ lies entirely inside $I_\Gamma$. Hence $\dm{\mathfrak{F}_t}<r$ for all $t\in[0,1]$. Thus each $\mathfrak{F}_t$ is a simplex in $\vr~(\Mg,r)$. Therefore $\{\mathfrak{F}_t\}_{t\in[0,1]}$ defines a deformation retraction of the entire subcomplex $I_{\K'}$ onto a vertex $\{q'\}$. Since the $I_{\K'}$ is fixed under $G_{\K'}$ and $F_1$ is $G_{\K'}$-invariant, $\{\mathfrak{F}_t\}_{t\in[0,1]}$ is $G_{\K'}$-invariant. Hence, $I'_{\K'}$  equivariantly contractible with respect to $G_{\K'}$ to $I_{\K'}$, which is $G_{\K'}$-equivariantly contractible to the vertex $\{q'\}$. Thus the cover $K'$ is an equivariant good cover of $|\vr~(\Mg,r)|$. Hence, by the equivariant nerve theorem \cite[Proposition 6.3]{LM26}, we conclude that
    $$|N(K')| \simeq_G |\vr~(\Mg,r)|.$$
    
We now have two collections of open covers: one is $\mathcal{U}$ for $\Mg$ and another is $K'$ for $|\vr~(\Mg,r)|$. We claim that $|N(K')|=|N(\mathcal{U}')|$. By construction of $K'$ we have $|N(K')|=|N(K)|$. Let $\K = \{K_{\sigma_0}, K_{\sigma_1}, \dots ,K_{\sigma_k}\}$. Then $\K \in N(K)$ if and only if $\bigcap_{i=0}^k K_{\sigma_i} \neq \varnothing$. Since each $K_{\sigma_i}$ is the full subcomplex on vertices in $ U_{\sigma_i} $, their intersection is the full subcomplex spanned by the vertices in $\bigcap_{i=0}^k U_{\sigma_i}$. This intersection has a vertex if and only if $\bigcap_{i=0}^k U_{\sigma_i}\neq \varnothing$. Also by construction of $K'$, we have $\bigcap_{i=0}^k K_{\sigma_i} \neq \varnothing$ if and only if $\bigcap_{i=0}^k K'_{\sigma_i} \neq \varnothing$. Thus we have 
        $$ \bigcap_{i=0}^k K'_{\sigma_i} \neq \varnothing \iff \bigcap_{i=0}^k K_{\sigma_i} \neq \varnothing \iff \bigcap_{i=0}^k U_{\sigma_i} \neq \varnothing,$$
    which implies $|N(K')|=|N(\mathcal{U}')|$. Therefore, by combining the above two homotopy equivalences, we get
        $$|\vr~(\Mg,r)| \simeq_G \Mg.$$
        
\end{proof}


\section{Equivariant Latschev's Theorem: Reconstruction from noisy data}\label{Sec_eqiv latschev's thm}

This section is dedicated to prove an equivariant version of Latschev's theorem. In the non-equivariant setup, Majhi established a quantitative version of Latschev's theorem for a closed, connected Riemannian manifold $\M$ and a compact metric space $S$ in \cite[Theorem 3.7]{Majhi25}. By using an approach similar to Majhi's, Komendarczyk–Majhi–Tran extended the result in \cite{KMT26} to the case where $\M$ is a compact geodesic space with curvature bounded above by $\kappa$.
In this work, we extend this quantitative approach to the equivariant setting, incorporating group action into the reconstruction process. As a consequence, we prove a stability result: sufficiently close compact length spaces with curvature bounded above, equipped with isometric $G$ action, have the same $G$-homotopy type. 
A naive extension of the proof of Latschev's theorem from \cite{Majhi25,KMT26} into the equivariant setting presents several difficulties in the proof. We first describe these difficulties and then explain the ideas we use to overcome them. To help our cause, we introduce the construction of orbit Rips complex. We state their result and a brief outline of the proof in the following.

\begin{theorem}[Quantative Latschev's Theorem{\cite[Theorem B]{KMT26}}] Let $\M$ be a compact geodesic space with curvature $\leq \kappa$. Let $S$ be a compact metric space and $\beta>0$ a number such that 
    $$\frac{1}{\zeta}\dGH(\M,S)< \beta < \frac{1}{1+2\zeta}\Delta(\M)$$
for some $0 < \zeta < 1/14$. Then $|\vr~(S,\beta)| \simeq \M$.    
\end{theorem}
    
The argument begins by constructing two simplicial maps  
$$\vr~(\M,(1-2\zeta)\beta) \xrightarrow{~~\phi~~} \vr~(S,\beta) \xrightarrow{~~\psi~~} \vr~(\M,(1+2\zeta)\beta).$$
These maps $\phi$ and $\psi$ are constructed using a correspondence $R$ with $\operatorname{dist}(R) < 2\zeta\beta$ arising from the Gromov--Hausdorff distance. More precisely, for each $p\in\M$, choose a point $\phi(p)\in S$ such that $(p,\phi(p))\in R$, and similarly choose a point in $\M$ corresponding to each point of $S$ to define $\psi$. Then author shows that the map $|\phi|\colon |\vr~(\M,(1-2\zeta)\beta)| \to |\vr~(S,\beta)|$ induces surjective homomorphism on all homotopy groups (see, \cite[Theorem B]{KMT26}). After that it is shown that $\psi \circ \phi$ is contiguous to $\iota \colon \vr~(\M,(1-2\zeta)\beta) \hookrightarrow \vr~(\M,(1+2\zeta)\beta)$. This implies that $|\phi|$ induces an injective homomorphism on all homotopy groups (see, \cite[Theorem B]{KMT26}). Hence, $|\phi|$ is a weak homotopy equivalence. By the Whitehead theorem, the author concludes that $|\phi|$ is a homotopy equivalence, and then completes the argument using the Hausmann theorem. 

A naive extension of the above construction to the equivariant setting does not guarantee the existence of an equivariant map from $\Mg$ to $\Sg$ arising from a $G$-correspondence. Indeed, let $R \in R_G(\Mg, \Sg)$ be a $G$-correspondence and let $p\in \Mg$ with stabilizer $G_p$. If such equivariant map $\phi$ exists, it must satisfy $\phi(p)= \phi(hp) = h\phi(p)$ for every $h\in G_p$. Therefore, $G_p \subseteq \operatorname{stab}_G({\phi(p)})$ must hold. However, this is not true in general. For example, Let $G={\mathbb{Z}}/{2\mathbb{Z}}$ act on $\Mg=\mathbb{S}^1$ by reflection about $Y$-axis, defined as $g \cdot (x,y)=(-x,y)$ for $g\neq e$. Take $\Sg=\Mg \setminus\{(0,1),(0,-1)\}$. Then $\Sg$ has no fixed point by $G$ but $\Mg$ has $\{(0,1),(0,-1)\}$. Hence, in this case there cannot exist any equivariant map from $\Mg$ to $\Sg$. 

To overcome this problem, we try to construct an equivariant map $\Sg \to \Mg$ instead of $\Mg \to \Sg$. Observe that there is a canonical map 
    \begin{myeq}\label{psi map definition 1}
        \psi \colon \Sg \to \Mg, \quad \text{defined by}, \quad \psi(x)\coloneq \Theta({R_x}).
    \end{myeq}
\noindent Where, $R_x=\{y\in \Mg \mid (x,y) \in R\}$. Under the assumptions of Theorem \ref{Equivariant Latschev's Theorem}, we have $\dm {R_x}  < \Delta(\Mg)$. It follows from Lemma \ref{Unique circumcenter} that ${R_x}$ has a unique circumcenter.
The advantage of this construction is that it resolves the stabilizer obstruction encountered above. Suppose that $h \in \operatorname{stab}_G(x)$. Since $R$ is a $G$-correspondence, the action of $h$ preserves $R_x$, i.e, $h\cdot R_x =R_x$. Hence, it also preserves its closure. Because the action of $G$ on $\Mg$ is isometric, $h$ sends a circumcenter of the closure of $R_x$ to another circumcenter of the same set. But the circumcenter is unique, so $h$ must fix it. Therefore, the point $\psi(x)$ is fixed by every element of the stabilizer of $x$.

Secondly, in the proof we show $G$-homotopy equivalence using the equivariant Whitehead theorem. This requires showing that the induced map $|\psi|^H \colon |\vr~(S,\beta)|^H \to |\vr~(\M,\beta')|^H$ is a weak homotopy equivalence for all $H$ subgroup $G$. While proving the surjectivity on the $m$-th homotopy group, we need to apply the simplicial approximation. In the equivariant setting, this requires the target complex to be a regular $G$-complex, meaning that whenever a simplex is invariant under a subgroup $H$ of $G$, all its faces are invariant under $H$. However, Rips complexes are not regular in general. For example, consider an abstract simplicial complex $\sigma=\{\{a\},\{b\},\{a,b\}\}$ and $G=\mathbb{Z}/2\mathbb{Z}$ acts on $\sigma$ by $g\cdot a=b$ and $g \cdot b = a $ for $g \neq e$. Then $g \cdot \sigma = \sigma$, but the vertices of $\sigma$ are not fixed by $G$. One might try to overcome this issue by taking at least two subdivisions of the target complex so that it becomes regular. However, this makes it difficult to keep track of the radius parameter, and the vertex set changes after subdivision. Consequently, it becomes difficult to use the original correspondence to choose a corresponding point in the domain.

Now we introduce a new combinatorial object, called the \emph{Orbit Rips Complex}, to overcome these difficulties.

\begin{definition}[Orbit Rips Complex]\label{Definition orbitr rips complex} Let $\Sg$ be a metric space with an isometric action of a finite group $G$, let $H$ be a subgroup of $G$ and $r \geq 0$. We define the $H$-orbit Rips complex of $\Sg$ at parameter $r$ as the simplicial complex whose vertices are $H$-orbits $O \subset S$ such that $\dm{O} < r$ and $\{O_0, O_1, \dots , O_k\}$ is a $k$-simplex if $\dm{\bigcup_{i=0}^kO_i} < r$. We will denote this by $\vr~^H(\Sg,r)$. 
\end{definition}

\begin{remark}
    Reader should not confuse the notation $\vr~^H(\Sg,r)$ with $H$-fixed point set. 
\end{remark}

\begin{example}
Let $G=D_3$, and let $\Sg$ be nine equally spaced points on $\mathbb{S}^1$ with angles $ 0^\circ,40^\circ,80^\circ,120^\circ,160^\circ,200^\circ,240^\circ,280^\circ,320^\circ$. The metric on $\Sg$ is induced by the arc-length distance on the unit circle. The action of $G$ on $\Sg$ is generated by a $120^\circ$ counterclockwise rotation and reflection about the horizontal axis. Consider the subgroup $H$ consisting of the rotations. The $H$-orbits are
$$O_0=\{0^\circ, 120^\circ, 240^\circ\}, \quad O_1=\{40^\circ, 160^\circ, 280^\circ\}, \text{ and} \quad O_2=\{80^\circ, 200^\circ, 320^\circ\} $$
which are indicated in red, blue, and green, respectively, in Figure \ref{Fig_orbit rips complex}. Observe that each orbit has a diameter of $2\pi/3$. Moreover, for distinct $i$ and $j$, $\dm{O_i \cup O_j} = 8\pi/9$, and the same is true for $O_0 \cup O_1 \cup O_2$. \\
Now the $H$-orbit Rips complexes for different values of $r$ are as follows:
\begin{itemize}
    \item Consider $r=2<2\pi/3$. Then $\vr~^H(\Sg,r)= \varnothing$.
    \item Next take, $r=2.5 > 2\pi/3$, Then $\vr~^H(\Sg,r)$ has $O_0, O_1, O_2$ as vertices. However, no two vertices form a simplex, as $\dm{O_i \cup O_j} = 8\pi/9 > 2.5$.
    \item Finally, when $r=3$ for different $i$ and $j$ we have $\dm{O_i \cup O_j} = \dm{O_0 \cup O_1 \cup O_2}= 8\pi/9 < 3$. Therefore, $\vr~^H(\Sg,r)$ is a $2$-simplex with vertices $O_0, O_1, O_2$.
\end{itemize}
 
\begin{figure}[htbp]\label{example H-orbit rips complex}
    \centering
\begin{tikzpicture}
    \draw[->] (-3,0) -- (3,0) node[right] {};
    \draw[->] (0,-3) -- (0,3) node[above] {};

    \draw (0,0) circle (2cm);

    \fill[red, opacity=0.15] (0:2cm) -- (120:2cm) -- (240:2cm) -- cycle;
    \draw[red, thick] (0:2cm) -- (120:2cm) -- (240:2cm) -- cycle;

    \fill[blue, opacity=0.15] (40:2cm) -- (160:2cm) -- (280:2cm) -- cycle;
    \draw[blue, thick] (40:2cm) -- (160:2cm) -- (280:2cm) -- cycle;

    \fill[green!70!black, opacity=0.15] (80:2cm) -- (200:2cm) -- (320:2cm) -- cycle;
    \draw[green!70!black, thick] (80:2cm) -- (200:2cm) -- (320:2cm) -- cycle; 
    
    \draw[->, >=latex, thick, black] (0:2.5cm) arc (0:120:2.5cm) node[midway, above right]{$120^\circ$};

    \foreach \angle in {0, 120, 240} {
        \fill[red] (\angle:2cm) circle (2.5pt);
    }

    \foreach \angle in {40, 160, 280} {
        \fill[blue] (\angle:2cm) circle (2.5pt);
    }

        \foreach \angle in {80, 200, 320} {
        \fill[green!70!black] (\angle:2cm) circle (2.5pt);
    }    
\end{tikzpicture}
    \quad
\begin{tikzpicture}{}
,        
        \coordinate (O0) at (90:1.2);
        \coordinate (O1) at (210:1.2);
        \coordinate (O2) at (330:1.2);
        
        \fill[red] (O0) circle (2.5pt) node[above] {\(O_0\)};
        \fill[blue] (O1) circle (2.5pt) node[below left] {\(O_1\)};
        \fill[green!70!black] (O2) circle (2.5pt) node[below right] {\(O_2\)};
        
        \node at (0, -2.5) {\(r=2.5\)};
\end{tikzpicture}
    \quad
\begin{tikzpicture}
        \coordinate (O0) at (90:1.2);
        \coordinate (O1) at (210:1.2);
        \coordinate (O2) at (330:1.2);
        
        \fill[gray!20] (O0) -- (O1) -- (O2) -- cycle; 
        \draw (O0) -- (O1) -- (O2) -- cycle;          
        
        \fill[red] (O0) circle (2.5pt) node[above] {\(O_0\)};
        \fill[blue] (O1) circle (2.5pt) node[below left] {\(O_1\)};
        \fill[green!70!black] (O2) circle (2.5pt) node[below right] {\(O_2\)};
        
        \node at (0, -2.5) {\(r=3\)};
\end{tikzpicture}
\caption{$H$-orbit Rips complexs for nine points on $\mathbb{S}^1$ at different radius}
\label{Fig_orbit rips complex}
\end{figure}
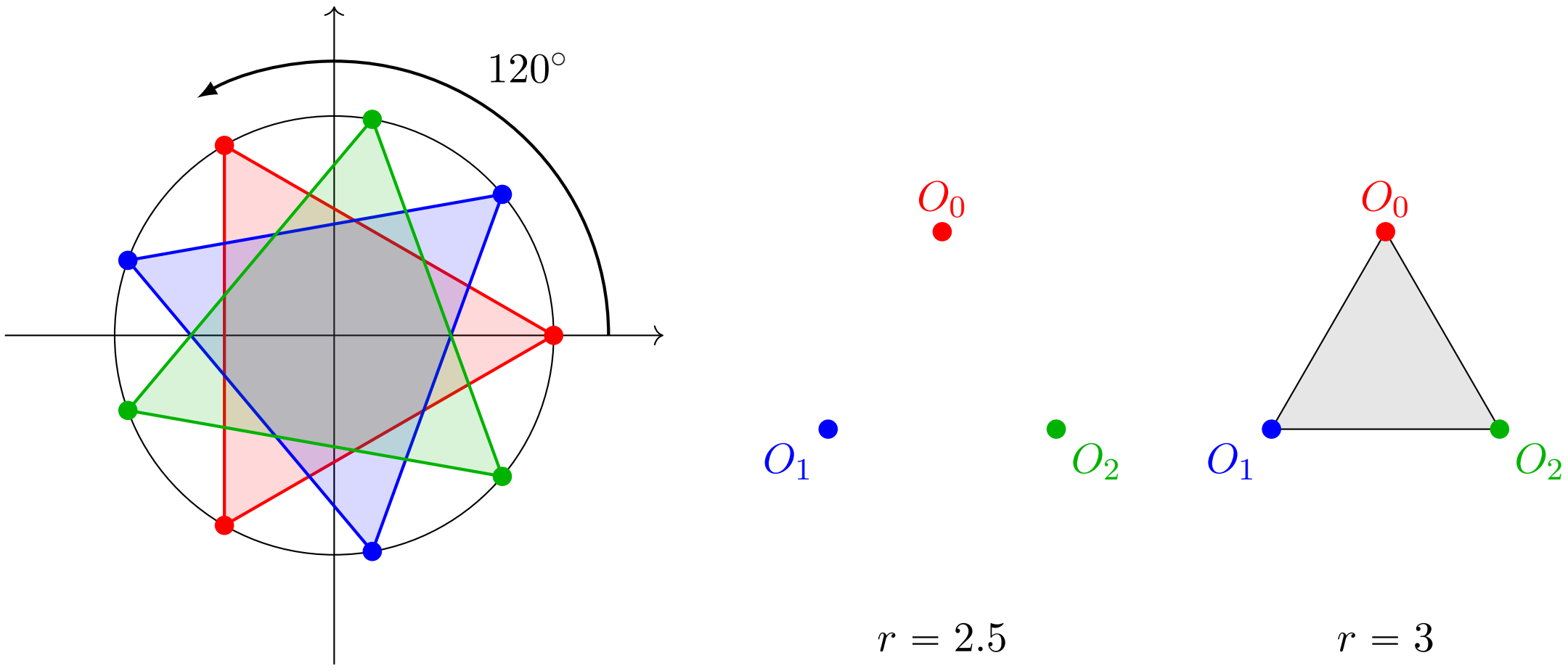

Observe that in the example above, when $r=2$, there is no simplex in $|\vr~(\Sg, r)|$ which is fixed by $H$. Consequently, $|\vr~(\Sg, 2)|^H = \varnothing$, which is homotopy equivalent to $|\vr~^H(\Sg,2)|$. When, $r=2.5$ the three sets $O_0,O_1,O_2$ each determine an $H$-invariant $2$-simplex in the $|\vr~(\Sg, r)|$. Under the action of $H$, the three vertices of each simplex are cyclically permuted. Thus, the $H$-fixed point set of the geometric realization of each simplex consists of its barycenters. Therefore, $|\vr~(\Sg, 2.5)|^H$ is homotopy equivalent to three distinct points, which is the same as $|\vr~^H(\Sg,2.5)|$. Similarly, we can verify the same for the case $r=3$. Hence, according to the the example $|\vr~^H(\Sg,r)|$ and $|\vr~(\Sg, r)|^H$ are homotopy equivalent.
    
\end{example}

The observation made in the example \ref{example H-orbit rips complex} holds more generally, as shown in the following proposition.

\begin{proposition}\label{Prop_orbit rips complex homotopy equivalent}
Let $\Sg$ be a metric space with an isometric action of a finite group $G$, and let $H$ be a subgroup of $G$. For any parameter $r \geq 0$, we have,
    $$|\vr~^H(\Sg,r)| \simeq |\vr~(\Sg, r)|^H.$$
\end{proposition}

\begin{proof}
We show this by constructing continuous maps in both directions, which are inverses of each other. Let $x\in |\vr~(\Sg)|^H$. Write $x = \sum_{s \in \Sg} \lambda_s s$. Since $x$ is fixed by all $h\in H$, we have
$$\begin{aligned}
     h\cdot x & = x \\
     h(\sum_{s \in \Sg} \lambda_s s) & = \sum_{s \in \Sg} \lambda_s s \\
     \sum_{s \in \Sg}  \lambda_s (h \cdot s) & = \sum_{s \in \Sg} \lambda_s s 
\end{aligned}$$
By the uniqueness of the barycentric coordinates, it follows that $\lambda_{h\cdot s}=\lambda_s$ for every $h\in H$ and $s\in \Sg$. Thus the coefficient $\lambda_s$ is constant on each $H$-orbit. For an $H$-orbit $O$, let $c_O$ denote the common coefficient. Define, $\mu_O \coloneq |O|\cdot c_O = \sum_{s\in O} \lambda_s$. Since the barycentric coordinates of $x$ sums to 1, we have $\sum_{O \in {\Sg/H}} \mu_O = \sum_{s \in \Sg} \lambda_s = 1$. We now define maps $f$ and $g$ as follows:
$$\begin{aligned}
    f \colon |\vr~(\Sg,r)|^H &\longrightarrow |\vr~^H(\Sg,r)| \\
    \sum_{s \in \Sg} \lambda_s s &\longmapsto \sum_{O \in {\Sg/H}} \mu_O \cdot O \\[1em]
    g \colon  |\vr~^H(\Sg,r)| &\longrightarrow |\vr~(\Sg,r)|^H \\
    \sum_{O \in {\Sg/H}} \mu_O \cdot O &\longmapsto \sum_{s \in \Sg} \frac{\mu_O}{|O|}s
\end{aligned}$$
It is immediate from the definitions that $f \circ g$ and $g \circ f$ are the identity maps. Moreover, on each simplex, both $f$ and $g$ are linear transformations. Hence, they are continuous on each simplex and therefore continuous on the corresponding geometric realizations. Thus, $f$ and $g$ are homeomorphisms, and in particular
    $$|\vr~^H(\Sg,r)| \simeq |\vr~(\Sg, r)|^H.$$
\end{proof}

\vspace{-.4cm}

\begin{mysubsection}{Equivariant Latschev's Theorem} The homotopy equivalence established above resolves the second obstruction discussed earlier. Proposition \ref{Prop_orbit rips complex homotopy equivalent} allows us to pass between $|\vr~(\Sg,r)|^H$ and $|\vr~^H(\Sg,r)|$ without changing the homotopy type. Since $|\vr~^H(\Sg,r)|$ is the geometric realization of a simplicial complex, we can apply the simplicial approximation theorem to it. The formal statement of the Equivariant Latschev's Theorem is as follows.

\begin{theorem}[Equivariant Latschev's Theorem]\label{Equivariant Latschev's Theorem}
Let $\Mg$ be a compact length space with curvature $\leq \kappa$ and $G$ be a finite group acting on it isometrically. Let $\Sg$ be a compact metric space equipped with an isometric group action. Suppose $\beta>0$ satisfies
    $$\frac{1}{\zeta} \dGGH(\Mg,\Sg) < \beta < \frac{1}{1+5\zeta}\Delta(\Mg)$$
for some $0 < \zeta \leq \frac{1}{14}$. Then $|\vr~(\Sg,\beta)| \simeq_G \Mg$.
\end{theorem}

The proof of the theorem is constructive. We first develop the necessary machinery and establish the intermediate results required for the proof. We then assemble them to obtain the desired conclusion.

Let $R \subset \Mg \times \Sg$ be a $G$-correspondence with distortion less than $2\beta \zeta$. For each $x \in \Sg$, define $R_x \coloneq \{ p \in \Mg \mid (p,x) \in R \}$. Since $\dm {R_x} < 2 \beta \zeta < (1+5 \zeta) \beta < \Delta(\Mg)$, it follows by the Lemma \ref{Unique circumcenter} that $R_x$ has a unique circumcenter. Thus the map $\psi \colon \Sg \to \Mg, \text{ defined by, } x \mapsto \Theta(R_x)$ is well-defined. Since the action is isometric and the circumcenter is unique, we have $g R_x= R_{gx}$, and hence $\psi$ is a $G$-map. We next show that the vertex map $\psi$ extends to a $G$-simplicial map
    \begin{myeq}\label{psi map definition 2}
        \psi \colon \vr~(\Sg, \beta) \to \vr~(\Mg, (1+5 \zeta)\beta).
    \end{myeq}
    
\noindent By \cite[Proposition 3.3]{Majhi25}, for every $p \in R_x$, $d_{\Mg} (\psi (x),p) \leq \frac{3}{4} \dm{R_x} < \frac{3}{4} (2 \beta \zeta) =\frac{3}{2} \beta \zeta$. Let $\sigma=\{ x_0, x_1, \dots, x_k \}$ be a $k$-simplex in $\vr~(\Sg, \beta)$. For each $i$ choose $p_i \in R_{x_i}$. Then
    $$\begin{aligned}
        d_{\Mg}(\psi(x_i),\psi(x_j)) &\leq d_{\Mg}(\psi(x_i), p_i)+d_{\Mg}(p_i,p_j)+d_{\Mg}(\psi(x_j), p_j) \\
        &< \frac{3}{2} \zeta \beta + d_{\Sg}(x_i,x_j) + 2\zeta\beta + \frac{3}{2} \zeta \beta \\
        & < 3\zeta \beta+ \beta + 2\zeta \beta = (1+5\zeta)\beta.
    \end{aligned}$$
Hence, $\{ \psi(x_0), \psi(x_1), \dots \psi(x_k) \}$ spans a simplex in $\vr~(\Mg, (1+5 \zeta)\beta)$, and therefore $\psi$ extends to a $G$-simplicial map. Consequently, it induces $|\psi| \colon |\vr~(\Sg, \beta)| \to |\vr~(\Mg, (1+5 \zeta)\beta)|$, a $G$-map on their geometric realizations. For every subgroup $H \leq G$, this further induces a map between the corresponding fixed-point sets,
    \begin{myeq}\label{|psi|^h map definition}
        |\psi|^H \colon |\vr~(\Sg, \beta)|^H \to |\vr~(\Mg, (1+5 \zeta)\beta)|^H.
    \end{myeq}
We now prove that $|\psi|^H$ is a weak homotopy equivalence. We first show that it induces a surjective homomorphism on the $m$-th homotopy group for $m \geq 0$, which is proven in the following lemma. 

\begin{lemma}\label{Surjectivity}
    Under the assumptions of Theorem \ref{Equivariant Latschev's Theorem}, the map 
        \begin{myeq}
            |\psi|^H_* \colon \pi_m (|\vr~(\Sg, \beta)|^H ) \to \pi_m (|\vr~(\Mg, (1+5 \zeta)\beta)|^H)
        \end{myeq}
     induced by \eqref{|psi|^h map definition} is surjective for all $m \geq 0$.
\end{lemma}

\begin{proof}
Proposition \ref{Prop_orbit rips complex homotopy equivalent} gives  $|\vr~^H(\Sg, \beta)| \simeq |\vr~(\Sg, \beta)|^H$. Since $\Mg$ is a metric space, we can similarly define the $H$-orbit Rips complex $\vr~^H(\Mg,\alpha)$ as in Definition \ref{Definition orbitr rips complex}. Another application of Proposition \ref{Prop_orbit rips complex homotopy equivalent} yields $|\vr~^H(\Mg, \alpha)| \simeq |\vr~(\Mg, \alpha)|^H$. Consequently, we have the following diagram:
    $$\xymatrix{
        |\vr~(\Sg, \beta)|^H \ar[rr]^{|\psi|^H} \ar[d]_{\simeq} && |\vr~(\Mg, (1+5\zeta)\beta)|^H \ar[d]^{\simeq}\\  
         |\vr~^H(\Sg, \beta)| \ar[rr]_{|\Psi^H|} && |\vr~^H(\Mg, (1+5\zeta)\beta)| 
        }$$
Here $\Psi^H$ is defined on the vertices by $\Psi^H(O) = \{ \psi(x) \mid x \in O\}$ and extends simplicially to the entire simplicial complex. Since $\psi$ is a $G$-map, it sends an $H$-orbit to an $H$-orbit. Thus, $\Psi^H$ is well defined, and the diagram commutes. Therefore, to prove the surjectivity of $|\psi|^H$, it is enough to prove the surjectivity of $|\Psi^H|$. To do this, we construct a simplicial map $\Phi^H \colon \vr~^H(\Mg,(1-2\zeta)\beta) \to \vr~^H(\Mg,\beta)$ and show that $\Psi^H \circ \Phi^H$ is contiguous to the inclusion $\iota^H \colon \vr~^H(\Mg,(1-2\zeta)\beta) \to \vr~^H(\Mg,(1+5\zeta)\beta)$. In other words, we consider
    $$
    \xymatrix{
         \vr~^H(\Mg,(1-2\zeta)\beta) \ar[r]^{\hspace{0.7cm}\Phi^H} \ar@/_2.5pc/[rr]_{\iota^H} & \vr~^H(\Sg,\beta) \ar[r]^{\Psi^H\hspace{0.7cm}} & \vr~^H(\Mg,(1+5\zeta)\beta)}$$
         
Let $O$ be a vertex of $\vr~^H(\Mg,(1-2\zeta)\beta)$, so $O$ is an $H$-orbit in $\Mg$. Choose a representative $p_O \in O$, i.e, $O= Hp_O$. By the definition of correspondence, consider $R_{p_O} = \{x \in \Sg \mid (p_O,x) \in R\}$. Choose a point $x_{p_O} \in R_{p_O}$ and define $\Phi^H$ on vertices by
    $$ \Phi^H(O) \coloneq H\cdot x_{p_O}$$

We claim that $\Psi^H$ extends to a simplicial map. Let $\{O_0, O_1, \dots O_k\}$ be a $k$-simplex in $\vr~^H(\Mg,(1-2\zeta)\beta)$. By definition, ${\dm{\bigcup_{i=0}^kO_i} <(1-2\zeta)\beta}$. We need to show that $\dm{\bigcup_{i=0}^k H\cdot x_{p_{O_i}}} < \beta$. Take any two points $hx_{p_{Oi}}, h'x_{p_{Oj}}$ in this union,where $h,h' \in H$. By construction, $({p_{Oi}},x_{p_{Oi}}) , ({p_{Oj}},x_{p_{Oj}}) \in R$. Since $R$ is a $G$-correspondence, we also have $(h{p_{Oi}},hx_{p_{Oi}}) , (h'{p_{Oj}},h'x_{p_{Oj}}) \in R$. Since, $\operatorname{dist}(R) < 2\zeta\beta$, it follows that
    $$\begin{aligned}
        d_{\Sg}(hx_{p_{O_i}},h'x_{p_{O_j}}) & < d_{\Mg}(h{p_{Oi}},hx_{p_{Oj}}) + 2\zeta \beta.\\
        & < (1-2\zeta)\beta +2\zeta \beta =\beta.
    \end{aligned}$$
Hence, $\dm{\bigcup_{i=0}^k H\cdot x_{p_{O_i}}} < \beta$ and therefore, $\Phi^H$ is simplicial. 

We next show that $\Psi^H \circ \Phi^H$ is contiguous to $\iota^H$. Let $\{O_0, O_1, \dots O_k\}$ be a $k$-simplex in $\vr~^H(\Mg,(1-2\zeta)\beta)$. It is enough to show that $(\bigcup_{i=0}^kO_i) \bigcup (\bigcup_{i=0}^k\Psi^H \circ \Phi^H (O_i)$ is a simplex in $\vr~^H(\Mg,(1+5\zeta)\beta)$. To do that we just verify that $\dm{(\bigcup_{i=0}^kO_i) \bigcup (\bigcup_{i=0}^k\Psi^H \circ \Phi^H (O_i))} < (1+5\zeta)\beta$. Since $\dm{\bigcup_{i=0}^kO_i} < (1-2\zeta)\beta$ and $\Phi^H \circ \Psi^H$ is simplicial, the only nontrivial case is when we consider $a \in O_i$ and $b\in \Psi^H \circ \Phi^H (O_j)$. It follows from the construction that, $O_j=H\cdot p_{O_j}, \Phi^H(O_j)= H \cdot x_{p_{Oj}}$ and $\Psi^H(H \cdot x_{p_{Oj}}) = H \cdot \psi(x_{p_{Oj}})$. In other words:
    $$\xymatrix{
        O_j= H \cdot p_{O_j} \ar@{|->}[r]^{\hspace{0.5cm}\Phi^H} &  H\cdot x_{p_{Oj}} \ar@{|->}[r]^{\Psi^H\hspace{0.3cm}} & H \cdot \psi(x_{p_{Oj}}) }$$
Thus, $b = h \cdot \psi(x_{p_{O_j}})$ for some $h \in H$. Since $a \in O_i$, $hp_{O_j} \in O_j $ and $\dm{\bigcup_{i=0}^kO_i} < (1-2\zeta)\beta$, we have $d_{\Mg}(a,h{p_{O_j}})< (1-2\zeta)\beta$. Moreover, since the action is isometric, we have $d_{\Mg}(h{p_{O_j}},h\psi(p_{O_j})) = d_{\Mg}({p_{O_j}},\psi(p_{O_j}))$. Now from the circumradius condition of \cite[Proposition 4.3]{Majhi25}, it follows that $d_{\Mg}({p_{O_j}},\psi(p_{O_j})) < \frac{3}{2} \zeta \beta$. Thus,
    $$\begin{aligned}
        d_{\Mg}(a,h\psi(x_{p_{O_j}})) & \leq d_{\Mg}(a,h{p_{O_j}}) + d_{\Mg}(h{p_{O_j}},h\psi(p_{O_j}))\\
        & < (1-2\zeta)\beta + d_{\Mg}({p_{O_j}},\psi(p_{O_j}))\\
        & < (1-2\zeta)\beta + \frac{3}{2} \zeta \beta =(1-\frac{1}{2}\zeta)\beta \\
        & < (1+5 \zeta)\beta.
    \end{aligned}$$
This shows that $(\bigcup_{i=0}^kO_i) \bigcup (\bigcup_{i=0}^k\Psi^H \circ \Phi^H (O_i))$ is a simplex in $\vr~^H(\Mg,(1+5\zeta)\beta)$. Therefore, $\Psi^H \circ \Phi^H$ is contiguous to $\iota^H$. Thus we have,
    \begin{myeq}\label{phi o psi homotopic to Id}
        |\Psi^H| \circ |\Phi^H| \simeq |\iota^H|.
    \end{myeq}
The equivariant Hausmann theorem, as proved in Theorem \ref{Equivariant Hausmann Theorem}, gives
    $$\Mg \simeq_G |\vr~(\Mg, (1-2\zeta)\beta)| \simeq_G |\vr~(\Mg, (1+5\zeta)\beta)|.$$
Restricting these equivalences to the $H$-fixed point sets and applying Proposition \ref{Prop_orbit rips complex homotopy equivalent}, we obtain
    $$\begin{aligned}
        {\Mg}^H & \simeq |\vr~(\Mg, (1-2\zeta)\beta)|^H \simeq |\vr~(\Mg, (1+5\zeta)\beta)|^H. \\
        & \simeq |\vr~^H(\Mg, (1-2\zeta)\beta)| \simeq |\vr~^H(\Mg, (1+5\zeta)\beta)|.
    \end{aligned}$$
Hence, $|\iota^H|$ is a homotopy equivalence. Therefore, it induces an isomorphism in each homotopy group. Let $x \in |\vr~^H(\Mg, (1-2\zeta)\beta)|$. The homotopy in \eqref{phi o psi homotopic to Id} gives a path $\gamma \colon |\iota^H|(x) \to (|\Psi^H| \circ |\Phi^H|)(x) $ for every $x \in |\vr~^H(\Mg, (1-2\zeta)\beta)|$. Consequently, $(|\Psi^H|_ \circ |\Phi^H|)(x)$ and $|\iota^H|(x)$ lies in the same path component. Hence, $|\Psi^H|_* \circ |\Phi^H|_* = |\iota^H|_* \colon \pi_0(|\vr~^H(\Mg, (1-2\zeta)\beta)|) \to \pi_0(|\vr~^H(\Mg, (1+5\zeta)\beta)|)$. For $m \geq 1$ , the induce maps satisfy 
    \begin{myeq}\label{phi^H *o psi^H* = gamma* o i^H}
        |\Psi^H|_* \circ |\Phi^H|_* = \gamma_* \circ |\iota^H|_*
    \end{myeq}
    
\noindent where $\gamma_* \colon \pi_m(|\vr~^H(\Mg, (1+5\zeta)\beta)|, |\iota^H|(x)) \to \pi_m(|\vr~^H(\Mg, (1+5\zeta)\beta)|, |\Psi^H| \circ |\Phi^H|)(x))$ induced by $\gamma$ is the change of base point isomorphism. Since the right-hand side of the equation \eqref{phi^H *o psi^H* = gamma* o i^H} is an isomorphism, so is $|\Psi^H|_* \circ |\Phi^H|_*$. Therefore, $|\Phi^H|_*$ is injective and  $|\Psi^H|_*$ is surjective in all the homotopy groups for every choice of basepoint.

\end{proof}

It remains to show that the map $|\psi|^H_*$ is injective. As in Lemma \ref{Surjectivity}, it suffices to prove that $|\Psi^H|_*$ is injective. We already proved that $|\Psi^H|_* \circ |\Phi^H|_*$ is an isomorphism and $|\Phi^H|_*$ is injective on all homotopy groups for every choice of base point. Now we claim that $|\Phi^H|_*$ is also surjective and hence an isomorphism on all homotopy groups. It then follows that $|\Psi^H|_*$ is also an isomorphism, and in particular, is injective. The surjectivity of $|\Phi^H|_*$ will follow from the following lemma.

\begin{lemma}\label{lifting lemma}
Let $H$ be a subgroup of a finite group $G$ and $\K$ be a finite pure simplicial complex. For any continuous map $\F \colon |\K| \to |\vr~^H(\Sg, \beta)|$, there exists a continuous map $\hat{\F} \colon |\K| \to |\vr~^H(\Mg, (1-2\zeta)\beta)|$ such that the following diagram commutes up to homotopy:
    $$
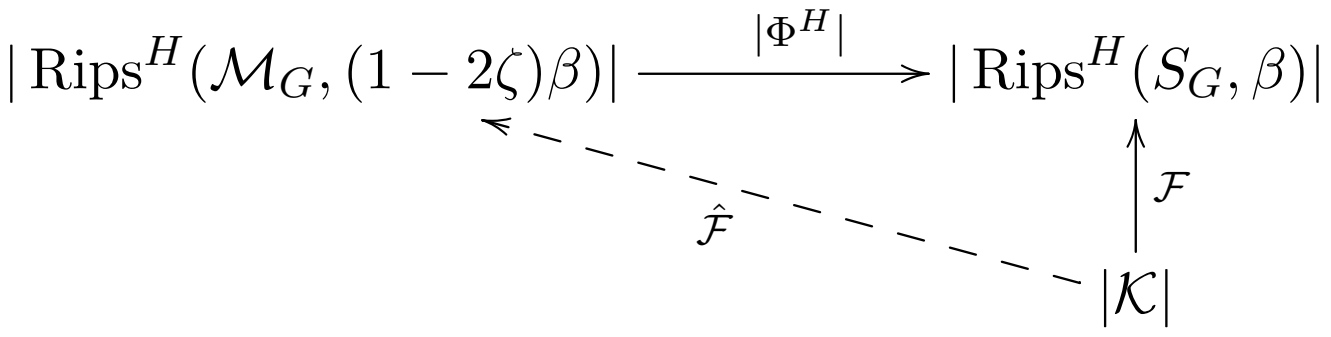
\xymatrix{
        |\vr~^H(\Mg, (1-2\zeta)\beta)| \ar[rr]^{\hspace{1cm}|\Phi^H|} && |\vr~^H(\Sg, \beta)| \\  
         && |\K| \ar@{-->}[llu]^{\hat{\F}} \ar[u]_{\F}
    }$$
    
\end{lemma}

\begin{proof}
We have both $\K$ and $|\vr~^H(\Sg, \beta)|$ are simplicial complexes. The simplicial approximation theorem guarantees that there exists a subdivision $\K'$ of $\K$ and a simplicial map $f \colon \K' \to \vr~^H(\Sg, \beta)$ such that $|f| \simeq \F$, after identifying $|\K'|$ with $|\K|$ via the canonical homeomorphism. Since subdivision preserves purity, we may replace $\K$ by $\K'$ and assume that $f\colon\K\to\vr~^H(\Sg,\beta)$ is simplicial. Let $h \colon |\operatorname{sd(\K)}| \to |\K|$ be the canonical linear homeomorphism. Each vertex of $|\operatorname{sd(\K)}|$ corresponds to a nonempty simplex $\sigma$ of $\K$ and $h$ sends that vertex to the barycenter of $\sigma$. Hence, it suffices to construct a simplicial map $\f \colon \operatorname{sd(\K)} \to \vr~^H(\Mg, (1-2\zeta)\beta)$ such that the following diagram commutes upto homotopy:
    $$
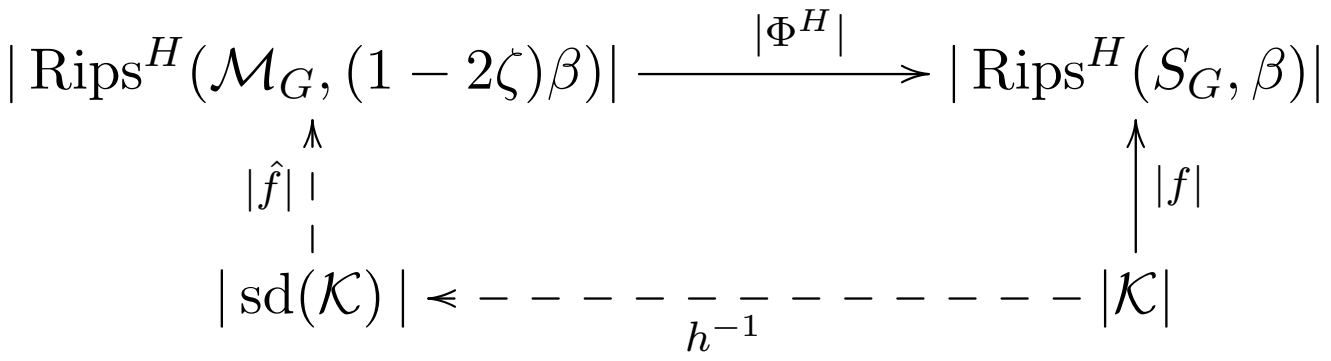
\xymatrix{
        |\vr~^H(\Mg, (1-2\zeta)\beta)| \ar[rr]^{\hspace{1cm}|\Phi^H|} && |\vr~^H(\Sg, \beta)| \\  
         |\operatorname{sd(\K)}| \ar@{-->}[u]^{|\f|}  && |\K| \ar@{-->}[ll]^{h^{-1}} \ar[u]_{|f|}
    }$$
         
Let $\sigma=\{y_0, y_1, \dots , y_k\}$ be a simplex in $\K$. Since $f$ is simplicial, $f(\sigma)= \{ f(y_0), f(y_1), \dots ,f(y_k)\}$ is also a simplex in $\vr~^H(\Sg, \beta)$. Each $f(y_i)$ is an $H$-orbit in $\Sg$ and $\dm{\bigcup_{i=0}^k f(y_i)} < \beta$. Choose a representative $s_i \in f(y_i)$ for each $i$. Recall that we have a $G$-correspondence $R$ with $\operatorname{dist}(R) < 2\zeta \beta$ already fixed above the equation \eqref{psi map definition 2}. Hence, for each $s_i \in \Sg$ choose $p_i \in \Mg$ with $(p_i,s_i) \in R$. Consider $\sigma'=\{Hp_0,Hp_1, \dots ,Hp_k\}$. We first show that $\dm{\bigcup_{i=0}^k Hp_i} < \Delta(\Mg)$. Take any two points $hp_a, h'p_b \in \bigcup_{i=0}^k Hp_i$. Since $R$ is a $G$-correspondence, we have $(hp_a,hs_a), (h'p_b,h's_b) \in R$. It follows from the definition of distortion that $d_{\Mg}(hp_a, h'p_b) < d_{\Sg}(hs_a,h's_b) + 2\zeta \beta $. Now $hs_a \in f(y_a)$ and $h's_b \in f(y_b)$ and $\dm{\bigcup_{i=0}^k f(y_i)} < \beta$. Hence,
    \begin{myeq}\label{diameter bound for sigma'_j}
        \begin{aligned}
            d_{\Mg}(hp_a, h'p_b) & < d_{\Sg}(hs_a,h's_b) + 2\zeta \beta \\
                  & <(1 + 2\zeta)\beta < (1+5\zeta)\beta < \Delta(\Mg).
        \end{aligned}
    \end{myeq}
    
\noindent Therefore, we get $\dm{\bigcup_{i=0}^k Hp_i} < (1+ 2\zeta)\beta< \Delta(\Mg)$. Again by the Lemma \ref{Unique circumcenter}, $\bigcup_{i=0}^k Hp_i$ has unique circumcenter, denoted by $\Theta(\bigcup_{i=0}^k Hp_i)$. Since the union $\bigcup_{i=0}^k Hp_i$ is invariant under the $H$-action and the circumcenter is unique, we have $\Theta(\bigcup_{i=0}^k Hp_i) \in \Mg^H$. We now define our required simplicial map $\f \colon \operatorname{sd}(\K) \to \vr~^H(\Mg, (1-2\zeta)\beta)$. Recall that each vertex of $\operatorname{sd}(K)$ corresponds to a simplex in $\K$. Let $\sig$ be a vertex in the $\operatorname{sd}(\K)$ coresponding to $\sigma$ in $\K$. Define, 
    \begin{myeq}
        \f(\sig) \coloneq \Theta(\bigcup_{i=0}^k Hp_i).
    \end{myeq}
    
\noindent For the simplicity of notation, we denote $\Theta(\bigcup_{i=0}^k Hp_i) = \Theta(\sigma')$. 
We next show that $\f$ is simplicial. Let $\tau = \{ \sig_0, \sig_1 , \dots, \sig_l\}$ be a $l$-simplex in $\operatorname{sd(\K)}$ where $\sigma_i \prec \sigma_{i+1}$ for $0 \leq i \leq l$ and $\sigma_i \in \K$. Then by definition 
\begin{myeq}
    \f(\tau) = \{\Theta(\sigma'_0), \Theta(\sigma'_1), \dots, \Theta(\sigma'_l)\}.
\end{myeq}

\noindent We have to verify $\dm{\f(\tau)} < (1-2\zeta)\beta$. It follows from \cite[Proposition 3.4]{Majhi25} that, $d_{\Mg}(\Theta({\sigma'_i}),\Theta(\sigma'_j)) \leq \frac{3}{4} \dm{\sigma'_j}$ for ${0\leq i \leq j \leq l}$. Hence,
    $$\begin{aligned}
        \dm{\f(\tau)} & = \dm{\{\Theta(\sigma'_0), \Theta(\sigma'_1), \dots, \Theta(\sigma'_l)\}}\\
            & = \max\limits_{0\leq i \leq j \leq l} \{\dm{ \Theta(\sigma'_i), \Theta(\sigma'_j)}\} \\
            &\leq \max\limits_{0\leq i \leq j \leq l} \{\frac{3}{4} \dm{\sigma'_j}\}\\
            & =  \frac{3}{4} \dm{\sigma'_l} \\
            & < \frac{3}{4} (1+2\zeta)\beta \hspace{0.5cm}\text{from }\eqref{diameter bound for sigma'_j}\\
            & < (1-2\zeta)\beta, \hspace{0.5cm}\text{since } \zeta \leq \frac{1}{14}.
    \end{aligned}$$
Therefore, for any simplex $\tau \in \operatorname{sd}(\K)$, we have $\f(\tau)$ is a simplex in $\vr~^H(\Mg, (1-2\zeta)\beta)$. Hence, $\f$ is simplicial. 

    Now we prove the homotopy relation between $f$ and $\Phi^H \circ \f$. Let $\sigma=\{y_o,y_1, \dots, y_k\}$ be a simplex in $\K$. We will show, $f(\sigma)\cup (\Phi^H \circ \f(\sig))$ is a simplex in $\vr~^H(\Sg, \beta)$. By definition, $f(\sigma)= \{ f(y_0), f(y_1), \dots ,f(y_k)\}$ and  $\f(\sig)= \Theta(\sigma')=\Theta(\bigcup_{i=0}^k Hp_i)$. Since $\Theta(\sigma') \in \Mg^H$, we have $H\Theta(\sigma')=\Theta(\sigma')$. Applying $\Phi^H$ we get $\Phi^H (\f(\sig))= \Phi^H(\Theta(\sigma')) = Hx_{\Theta(\sigma')}$, where $x_{\Theta(\sigma')} \in \Sg$ is chosen so that $(\Theta(\sigma'), x_{\Theta(\sigma')}) \in R$. It remains to show $\dm{\bigcup_{i=0}^k f(y_i) \bigcup H{x_{\Theta(\sigma')}}} < \beta$. Since $f$ is simplicial $\dm{\bigcup_{i=0}^k Hf(y_i)} < \beta$. Take two points $h_1s_i \in  f(v_i)$ and $h_2x_{\Theta(\sigma')} \in H{x_{\Theta(\sigma')}}$. Thus,
    \begin{align*}
        d_{\Sg}(h_1s_i,h_2x_{\Theta(\sigma')}) & = d_{\Sg}(s_i,h_1^{-1}h_2x_{\Theta(\sigma')}) \\
        & = d_{\Sg}(s_i,hx_{\Theta(\sigma')}) \hspace{0.5cm}[h=h_1^{-1}h_2]\\
        & < d_{\Mg}(p_i, \Theta(\sigma')) + 2\zeta\beta \hspace{0.5cm}\\
        & \hspace{1cm}[\text{since, }(p_i,s_i),(\Theta(\sigma'),hx_{\Theta(\sigma')}) \in R \text{ and } \operatorname{dist(R)< 2\zeta\beta}]\\
        & <\frac{3}{4}(\dm{\sigma'}) + 2\zeta\beta \\
        & <\frac{3}{4}(1+2\zeta)\beta +2\zeta\beta \\
        & \leq \beta \hspace{0.5cm} \text{since, } \zeta \leq \frac{1}{14}.
     \end{align*}
Hence, $\dm{H{x_{\Theta(\sigma')}}\bigcup_{i=0}^k f(y_i)} < \beta$. Therefore by \cite[Proposition A.2]{Majhi25}, we have
    \begin{myeq}
        |\Phi^H \circ \f| \simeq |f| \circ h.
    \end{myeq}

\noindent Thus by taking $\hat{\F} \coloneq |\f| \circ h^{-1} \colon |\K| \to |\vr~^H(\Mg, (1-2\zeta)\beta)|$, we obtain
    \begin{myeq}
        |\Phi^H| \circ \hat{\F} = |\Phi^H| \circ |\f| \circ h^{-1} \simeq |f| \simeq F.
    \end{myeq}
This completes the proof.
\end{proof}

\begin{corollary}\label{lifting corollary}
Let $H$ be a subgroup of a finite group $G$. For every $m \geq 0$, the map induced by $\Phi^H$ on the $m$-th homotopy group,
    $$(\Phi^H)_* \colon \pi_m(|\vr~^H(\Mg,(1-2\zeta)\beta)|) \to \pi_m(|\vr~^H(\Sg,\beta)|),$$
is surjective.
\end{corollary}
\begin{proof}
Let $m=0$. Take $\K = a$, the one-point complex. This is a finite pure $0$-complex. Let $\F \colon |K| \to |\vr~^H(\Sg,\beta)|$ be any continuous map and $\F(a)=b \in |\vr~^H(\Sg,\beta)|$. Then by the Lemma \ref{lifting lemma}, there exits a continuous map $\hat{\F} \colon |K| \to |\vr~^H(\Mg,(1-2\zeta)\beta)|$ such that 
    $$|\Phi^H| \circ \hat{\F} \simeq \F.$$
Since $|\K|$ is a point, consider $\hat{\F}(a)=c$. The homotopy above says that $b$ is connected via a path to the point $|\Phi^H|(c)$ in $|\vr~^H(\Sg,\beta)|$. Hence, $b$ and $|\Phi^H|(c)$ lie in the same path component of $|\vr~^H(\Sg,\beta)|$. Therefore, every path component of $|\vr~^H(\Sg,\beta)|$ contains a point in the image of $|\Phi^H|$. Consequently, the induced map 
    $$(\Phi^H)_* \colon \pi_0(|\vr~^H(\Mg,(1-2\zeta)\beta)|) \to \pi_0(|\vr~^H(\Sg,\beta)|),$$
is surjective.

Now consider $m\geq 1$. Take $\K$ to be a triangulation of the $m$-dimensional sphere $\mathbb{S}^m$. This is a finite pure $m$-complex. Let $[\eta] \in \pi_m(|\vr~^H(\Sg,\beta)|)$ be a homotopy class, represented by a continuous map $\eta \colon \mathbb{S}^m \to |\vr~^H(\Sg,\beta)|$. Since $|\K| \cong \mathbb{S}^m$, we may take $\eta = F \colon |\K| \to |\vr~^H(\Sg,\beta)|$. Again by Lemma \ref{lifting lemma}, there exists a continuous map $\hat{\F} \colon |K| \to |\vr~^H(\Mg,(1-2\zeta)\beta)|$ such that 
    $$|\Phi^H| \circ \hat{\F} \simeq \F.$$
On the homotopy groups, this gives
    $$[\eta] = [F] = (\Phi^H)_*([\hat{\F}]).$$
Since $[\eta]$ was arbitrary, $(\Phi^H)_*$ is surjective on $\pi_m$. 

Combining both the cases we get the map $(\Phi^H)_*$ is surjective on $\pi_m$ for $m\geq 0$.
\end{proof}

The following lemma follows from Corollary \ref{lifting corollary}, as explained before Lemma \ref{lifting lemma}.

\begin{lemma}\label{injectivity}
Under the assumptions of Theorem \ref{Equivariant Latschev's Theorem}, the map induced by \eqref{|psi|^h map definition}
    $$ |\psi|^H_* \colon \pi_m (|\vr~(\Sg, \beta)|^H ) \to \pi_m (|\vr~(\Mg, (1+5 \zeta)\beta)|^H) $$
is injective for all $m \geq 0$.
\end{lemma}

\begin{proof}[Proof of Theorem \ref{Equivariant Latschev's Theorem}]
 With notations as above, it follows from Lemmas \ref{Surjectivity} and \ref{injectivity} that the induced map $|\psi|^H_* \colon \pi_m (|\vr~(\Sg, \beta)|^H ) \to \pi_m (|\vr~(\Mg, (1+5 \zeta)\beta)|^H)$ is both surjective and injective for every choice of base point. Since $H$ is an arbitrary subgroup of $G$, the map $|\psi|^H$ is a weak equivalence for every $H \leq G$. The equivariant Whitehead theorem therefore implies that $|\psi| \colon |\vr~(\Sg, \beta)| \to |\vr~(\Mg, (1+5 \zeta)\beta)|$ is a $G$-homotopy equivalence. In other words,
    \begin{myeq}
        |\vr~(\Sg, \beta)| \simeq_G |\vr~(\Mg, (1+5 \zeta)\beta)|
    \end{myeq}
Finally, the equivariant Hausmann theorem (Theorem \ref{Equivariant Hausmann Theorem}) gives
    \begin{myeq}
        \Mg \simeq_G |\vr~(\Mg, (1+5 \zeta)\beta)| \simeq_G |\vr~(\Sg, \beta)|
    \end{myeq}
This completes the proof of Theorem \ref{Equivariant Latschev's Theorem}.   
\end{proof}

The following theorem is an immediate consequence of the equivariant Hausmann theorem (Theorem \ref{Equivariant Hausmann Theorem}) and the equivariant Latschev theorem (Theorem \ref{Equivariant Latschev's Theorem}). It establishes a topological stability result in the equivariant setting. It shows that the $G$-homotopy type of compact length spaces with curvature bounded above by $\kappa$ is stable under sufficiently small equivariant Gromov-Hausdorff perturbations. A corresponding stability result in the non-equivariant setting is given in \cite[Theorem C]{KMT26}.

\begin{theorem}\label{Eq_stability result}
    Let $\Mg$ and $\Mg'$ be compact length spaces of curvature $\leq \kappa$ and $G$ be a finite group acting isometrically on both spaces. Suppose  
         $$\frac{1}{\zeta} \dGGH(\Mg,\Mg')  < \frac{1}{1+5\zeta} \min \{\Delta(\Mg), \Delta(\Mg')\}$$
    for some $0 < \zeta \leq \frac{1}{14}$. Then $\Mg \simeq _G \Mg'$.
\end{theorem}

\begin{proof}
    Let $\beta$ be a real number satisfying $\frac{1}{\zeta} \dGGH(\Mg,\Mg') < \beta < \frac{1}{1+5\zeta} \min \{\Delta(\Mg), \Delta(\Mg')\}$. Applying the Equivariant Latschev Theorem (Theorem \ref{Equivariant Latschev's Theorem}) with $\Mg'$ as the sample metric space, we obtain $\vr~(\Mg', \beta) \simeq_G \Mg$. Moreover we have $\beta < \Delta(\Mg)$. Hence, the equivariant Hausmann theorem (Theorem \ref{Equivariant Hausmann Theorem}) gives
        $$\Mg' \simeq_G \vr~(\Mg', \beta).$$
    Combining these two equivalences, we conclude that
        $$\Mg' \simeq_G \Mg.$$
\end{proof}
\end{mysubsection}

\subsection*{Acknowledgements}
The first author thanks IIT Kanpur for its PhD fellowship. The second author thanks IIT Kanpur for its postdoctoral fellowship.


\newcommand{\etalchar}[1]{$^{#1}$}
\providecommand{\bysame}{\leavevmode\hbox to3em{\hrulefill}\thinspace}
\providecommand{\MR}{\relax\ifhmode\unskip\space\fi MR }
\providecommand{\MRhref}[2]{%
  \href{http://www.ams.org/mathscinet-getitem?mr=#1}{#2}
}
\providecommand{\href}[2]{#2}

\end{document}